\documentclass[a4paper,12pt]{article}
\usepackage{hyperref}
\hypersetup{
	colorlinks=true,
	linktoc=all,
	linkcolor=red,     
	citecolor=blue,     
}
\usepackage{graphicx}
\usepackage{amsmath,amssymb,amsfonts,amsthm,graphics,enumitem}
\usepackage{latexsym, bm}
\usepackage{multicol}
\usepackage{indentfirst}
\usepackage{tikz}
\usepackage{mathtools}
\usepackage{setspace}
\newtheorem{theorem}{Theorem}[section]
\newtheorem{lemma}{Lemma}[section]

\newtheorem{corollary}{Corollary}[section]
\newtheorem{proposition}{Proposition}[section]
\newtheorem{definition}{Definition}[section]

\newtheorem{conjecture}{Conjecture}[section]
\newtheorem{remark}{Remark}[section]

\newtheorem{comment}{Comment}[section]

\newcommand{\ignore}[1]{}
\newtheorem{claimnum}{Claim}

\begin{document}
	\noindent
	\begin{spacing}{1}
		
		\title {Sharp degree conditions for the connectivity of friends-and-strangers graphs}
		\date{}
		
		\author{
			Hong--Jian Lai$^{1,2}$
			\hspace{0.4cm}
			Lihua You$^{3,4}$
				\hspace{0.4cm}
			Xiaoxue Zhang$^3$
				\hspace{0.4cm}
			Xinghui Zhao$^3$
		}
		
		\maketitle
			\footnotetext[1]{School of Mathematics and Systems Science, Guangdong Polytechnic Normal University,	Guangzhou 510665, P. R. China.}
		\footnotetext[2]{Department of Mathematics, West Virginia University, Morgantown, WV, USA.}
		\footnotetext[3]{School of Mathematical Sciences, South China Normal University, Guangzhou, 510631, P. R. China.}
		\footnotetext[4]{Key Laboratory of Mathematical Foundation and Computation in Nonlinear Sciences of Guangdong Higher Education Institutes, South China Normal University.}
		\footnotetext[5]{Corresponding author: Hong--Jian Lai. E-mail: {\tt hjlai2015@hotmail.com} (H.--J. Lai), {\tt ylhua@scnu.edu.cn} (L. You), {\tt zhang\_xx1209@163.com} (X. Zhang),  {\tt xhzhao@m.scnu.edu.cn} (X. Zhao). }

	\begin{abstract}
		 Let $X$ and $Y$ be two graphs of order $n$. The friends-and-strangers graph $\textup{FS}(X,Y)$ is defined as the graph whose vertices are the bijections from $V(X)$ to $V(Y)$, where two bijections $\sigma$ and $\sigma'$ are adjacent if and only if they differ only on two vertices $u, v$ that are adjacent in $X$, and $\sigma(u)\sigma(v)$ is an edge of $Y$. It has been a central problem to seek conditions on $X$ and $Y$ to warrant the connectivity of $\textup{FS}(X,Y)$. Let $d_i(G)$ denote the $i$-th smallest vertex degree in a graph $G$. Establishing stronger versions of a Bangachev conjecture, we prove that if $X$ and $Y$ are connected graphs and
		 $ 2\min\{d_1(X)+d_2(X), d_1(Y)+d_2(Y)\} + 3\max\{d_1(X)+d_2(X), d_1(Y)+d_2(Y)\} \geq 6n-3$,
		 then $\textup{FS}(X,Y)$ is connected. We also prove that, letting
		 $ \Delta_2(X) = \max_{u'v'\in E(X)} |N_X[u'] \cup N_X[v']|$ and $\delta_2(Y) = \min_{uv\notin E(Y)}(d_Y(u) + d_Y(v))$,
		 if $X$ and $Y$ are connected graphs and $\Delta_2(X) + \delta_2(Y) \geq 2n+1$, then $\textup{FS}(X,Y)$ is connected. This last result answers another conjecture of Bangachev in the negative.
		\end{abstract}
		
		
		
		\section{Introduction}
 \hspace{1.5em}Throughout this paper, we consider only finite, undirected and simple  graphs. In 2021, Defant and Kravitz \cite{dc} first formally defined the \emph{friends-and-strangers graphs} as follows.
\begin{definition}[\upshape\cite{dc}]\label{d1}
	Let $X$ and $Y$ be two graphs, each with $n$ vertices. The friends-and-strangers graph $\textup{FS}(X,Y)$ of $X$ and $Y$ is a graph with vertex set consisting of all bijections $\sigma: V(X)\rightarrow V(Y)$. Two such bijections $\sigma$ and $\tau$ are adjacent if and only if there exist two distinct vertices $u',v'\in V(X)$ such that:
	
	$\bullet$ $u'v'\in E(X)$ and $\sigma(u')\sigma(v')\in E(Y)$;
	
	$\bullet$  $\sigma(u')=\tau(v')$,  $\sigma(v')=\tau(u')$ and  $\sigma(w')=\tau(w')$ for all $w'\in V(X)\setminus \{u',v'\}$.
\end{definition}

In fact, the friends-and-strangers graph $\textup{FS}(X,Y)$ can be understood in the following nontechnical way. Regard $V(X)$ as a set of $n$ distinct positions and $V(Y)$  as a set of $n$ distinct people. Two people are friends exactly when  they are adjacent in $Y$, and  two positions are  adjacent exactly when  they are adjacent in $X$. A bijection from $V(X)$ to $V(Y)$ represents $n$ people standing on these $n$ positions such that each person stands on  exactly one position. At each point in time, two people can swap their positions exactly when  they are friends and the two positions they stand in are adjacent. When multiple swaps are permitted, a natural question is how one can transition between different configurations. In particular, under what conditions can any two given configurations be reached from one to the other by a finite sequence of swaps? In other words, under what conditions on the graphs $X$ and $Y$ is $\textup{FS}(X,Y)$ connected?

A classic example is the  famous 15-puzzle, which corresponds to $\textup{FS}(S_{16}, G_{4\times4})$; see, e.g., \cite{B} for details. Generalizing  the 15-puzzle, Wilson \cite{w} has provided the sufficient and necessary conditions for $\textup{FS}(S_n,Y)$ to be connected.

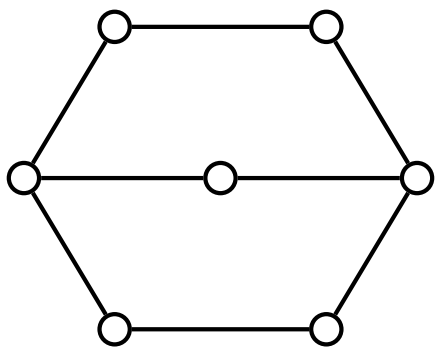
\begin{figure}[ht]
	\centering
	\begin{tikzpicture}[
		scale=1,
		round/.style={circle, draw, thick, minimum size=6mm},  smallv/.style={
			circle, 
			draw, 
			thick, 
			inner sep=0pt,     
			minimum size=2mm 
		}
		]
		
		\node[smallv] (v1) at (0, 0)  {};
		\node[smallv] (v2) at (1.4, 0)  {};
		\node[smallv] (v3) at (2.0, -1)  {};
		\node[smallv] (v4) at (-0.6, -1)  {};
		\node[smallv] (v5) at (0, -2)  {};
		\node[smallv] (v6) at (1.4, -2)  {};
		\node[smallv] (v7) at (0.7, -1)  {};
		
		\draw[thick] (v1)--(v2);
		\draw[thick] (v2)--(v3);
		\draw[thick] (v1)--(v4);
		\draw[thick] (v5)--(v4);
		\draw[thick] (v5)--(v6);
		\draw[thick] (v6)--(v3);
		\draw[thick] (v7)--(v3);
		\draw[thick] (v7)--(v4);
	\end{tikzpicture}
	\caption{ Graph  $\theta_0$.}\label{Figure 1}
\end{figure}

\begin{theorem}[\upshape\cite{w}]\label{th1}
	Let $Y$ be a graph of order $n\geq4$. Then $\textup{FS}(S_n,Y)$ is connected if and only if $Y$ is $2$-connected, non-bipartite and  $Y\not\in\{ C_n,\theta_0\}$, where $\theta_0$ is shown in Figure \ref{Figure 1}. 
\end{theorem}
		\vspace{-4.5mm}

Whether $\textup{FS}(X,Y)$ is connected, as one of the most fundamental and important questions, has attracted extensive research, which can be roughly divided into the following three categories: {\rm(I)} parameter restrictions on $X$ and $Y$, such as lower bounds on their minimum degrees \cite{Al,B,k,Ma}, and lower bounds on the sum of their maximum degree and connectivity \cite{zhao}; {\rm(II)} either $X$ or $Y$ is a specific graph, such as stars \cite{w}, paths \cite{dc}, cycles \cite{dc}, complete bipartite graphs \cite{wang2}, complete multipartite graphs \cite{zhu}, lollipop graphs \cite{wang3}, spiders \cite{dc2} and so on; and {\rm(III)} both $X$ and $Y$ are random graphs \cite{Al,a,wang,k}. It is worth mentioning that, in addition to the connectivity of $\textup{FS}(X,Y)$, the diameter of $\textup{FS}(X,Y)$ (see \cite{Ak,Je,Ma}, etc) and the condition under which $\textup{FS}(X,Y)$ has exactly two connected components when both $X$ and $Y$ are bipartite (see \cite{Je2,Al,B}, etc) have also attracted the attention of some researchers.

In this paper, we focus on {\rm(I)}. In 2022, Alon et al. \cite{Al} were the first to examine what condition on the minimum degrees of graphs $X$ and $Y$ suffices to guarantee the connectivity of $\textup{FS}(X,Y)$ (see Theorem \ref{th2}), and  proposed   Conjecture \ref{c1}.
\begin{theorem}[\upshape\cite{Al}]\label{th2}
		For each $n\geq1$, let $\delta^*$ denote the smallest nonnegative integer such that whenever  $X$ and $Y$ are $n$-vertex graphs with $\delta(X)\geq \delta^*$ and $\delta(Y)\geq \delta^*$, the  $\textup{FS}(X,Y)$ is connected. We have $\delta^*\geq \frac{3}{5}n-2$. If $n\geq 16$, then $\delta^*\leq \frac{9}{14}n+2$.
\end{theorem}

\begin{conjecture}[\upshape\cite{Al}]\label{c1}
	$\delta^*=\frac{3}{5}n+O(1)$.
\end{conjecture}

Bangachev \cite{B} further obtained a stronger result on the minimum degree condition for $X$ and $Y$ that guarantees the connectivity of $\textup{FS}(X,Y)$ (see Theorem \ref{th3}). Combining Theorem \ref{th2} and Theorem \ref{th3}, he proved Conjecture \ref{c1}, and additionally  proposed Conjecture \ref{c2}.

	\begin{theorem}[\upshape\cite{B}]\label{th3}
	Let $X$ and $Y$ be two connected graphs on $n\geq6$ vertices.  If $\delta(X),\delta(Y)>\frac{n}{2}$ and  $2\min\{\delta(X),\delta(Y)\}+3\max\{\delta(X),\delta(Y)\}\geq3n$, then $\textup{FS}(X,Y)$ is connected.
\end{theorem}

\begin{conjecture}[\upshape\cite{B}]\label{c2}
		Suppose that $X$ and $Y$ are two connected n-vertex graphs satisfying the condition $2\min\{\delta(X),\delta(Y)\}+3\max\{\delta(X),\delta(Y)\}\geq3n$. Then $\textup{FS}(X,Y)$ is connected.
\end{conjecture}

Recently, Mawhinney \cite{Ma} proved Conjecture \ref{c2}.
Furthermore, Bangachev \cite{B}  proved  $3n$ is an asymptotically optimal lower bound in Conjecture \ref{c2} (see Proposition \ref{pp}),     and further proposed a stronger conjecture (see Conjecture \ref{c5}).

\begin{proposition}[\upshape\cite{B}]\label{pp}
	Suppose that $n\geq k\geq 5$ are integers. Then there exist connected graphs $X$ and $Y$ such that $\delta(X)\geq \frac{3n}{k}-4$, $\delta(Y) \geq \frac{(k-2)n}{k}-3$, and $\textup{FS}(X,Y)$ is disconnected.
\end{proposition}

\begin{conjecture}[\upshape\cite{B}]\label{c5}
	There exists a constant $c > 0$ such that for any three positive integers $n, t_1, t_2$ satisfying $$2 \min\{t_1, t_2\} + 3 \max\{t_1, t_2\} \leq 3n - c, \quad t_1 \leq n - 1, \quad t_2 \leq n - 1,$$ there exist two connected  $n$-vertex graphs $X$ and $Y$ with $\delta(X) = t_1$ and $\delta(Y) = t_2$ such that $\textup{FS}(X, Y)$ is disconnected.
\end{conjecture}

  A direct observation is that for $n\neq 2k-3$, the graphs $X$ and $Y$ constructed in the proof of Proposition \ref{pp} satisfy $d_1(X)=d_2(X)$ and $d_1(Y)=d_2(Y)$, where $d_i(G)$ denotes the $i$-th smallest vertex degree in a graph $G$. Therefore, it is natural to consider the influence of $d_2(X)$ and $d_2(Y)$ on the connectivity of $\textup{FS}(X,Y)$.

Our main result is as follows:

	\begin{theorem}\label{t2}
	Let $X$ and $Y$ be two connected graphs on $n\geq3$ vertices.  If  $ 2\min\{d_1(X)+d_2(X), d_1(Y)+d_2(Y)\} + 3\max\{d_1(X)+d_2(X), d_1(Y)+d_2(Y)\} \geq 6n-3$, then $\textup{FS}(X,Y)$ is connected.
\end{theorem}

For convenience, we define $\Delta_2(X)=\max\limits_{u'v'\in E(X)}|N_X[u']\cup N_X[v']|$, and $\delta_2(Y)=\min\limits_{uv\notin E(Y)}(d_Y(u)+d_Y(v))$ if $Y\not\cong K_n$, while $\delta_2(Y)=+\infty$ otherwise.   While proving  Theorem \ref{t2}, we also establish two additional theorems as follows:

	\begin{theorem}\label{t3}
	Let $X$ and $Y$ be two connected graphs on $n\geq3$ vertices.  If  $\Delta_2(X)+\delta_2(Y)\geq2n+1$, then $\textup{FS}(X,Y)$ is connected.
\end{theorem}

\begin{theorem}\label{t1}
	Let $X$ and $Y$ be  two connected graphs on $n\geq3$ vertices.  If  $2\min\{\delta(X),\delta(Y)\}+3\max\{\delta(X),\delta(Y)\}\geq3n-1$, then $\textup{FS}(X,Y)$ is connected.
\end{theorem}

Clearly,  both Theorem \ref{t1} and Theorem \ref{t2} not only confirm Conjecture \ref{c2} but also establish stronger versions of it.  In addition, we also prove that both the lower bound $6n-3$ in Theorem \ref{t2}  and the lower bound $3n-1$ in Theorem \ref{t1} are optimal.



	The organization of this paper is as follows. In Section 2, we introduce some notation, concepts, and known results needed for our study. In Sections 3, 4, and 5, we prove Theorem \ref{t3}, Theorem \ref{t1}, and Theorem \ref{t2}, respectively. Finally, in Section 6, we summarize the work of this paper, where we show that Theorem \ref{t3} is not subsumed by Theorem \ref{t2} and provide a negative answer to Conjecture \ref{c5} by applying Theorem \ref{t3}.

		\section{Preliminaries}
		
		\subsection{Notation and concepts}
        In this subsection, we introduce some notation and concepts that will be used throughout this paper.

		First, we introduce some basic notation and concepts for graphs. 
		
		$\bullet$ Let $G=(V(G),E(G))$ be an $n$-vertex graph, where $V(G)$ is the vertex set of $G$ and $E(G)$ is the edge set of $G$.
		
		$\bullet$ For two vertices $u,v\in V(G)$, we write $uv\in E(G)$ if $u$ and $v$ are adjacent in $G$, and write $uv\notin E(G)$ otherwise.
		
	$\bullet$	For two vertices $u,v\in V(G)$, we write
		$u \overset{\scriptscriptstyle G}{\sim} v$ if $u$ and $v$ belong to the same connected component of $G$, and 	$u \not\overset{\scriptscriptstyle G}{\sim} v$, otherwise. When there is no ambiguity, we simply write $u\sim v$ and $u\not\sim v$, respectively.
		
	$\bullet$	For disjoint subsets $U, W \subseteq V(G)$, denote by $G[U]$ the induced subgraph on $U$,  by $G[U,W]$ the bipartite subgraph with parts $U$ and $W$ and edge set $\{uv: u\in U, v\in W\}$, and by $G-U$ the induced subgraph of $G$ on  $V(G)\backslash U$. For an edge $uv \in E(G)$, we use $G-uv$ to denote the graph obtained from $G$ by deleting $uv$.
		
		$\bullet$ For a vertex $v \in V(G)$, denote by $N_G(v)$ the neighbourhood of $v$ in $G$,  define  $d_G(v) = |N_G(v)|$ to be the degree of $v$, and $N_G[v]=N_G(v)\cup \{v\}$.
		
			$\bullet$ For a positive integer $i$, denote by $d_i(G)$ the $i$-th smallest vertex degree in $G$. In particular, the minimum and maximum degrees of $G$ are denoted by $\delta(G)=d_1(G)$ and $\Delta(G)=d_n(G)$, respectively.
			
			$\bullet$ We use $P_n$, $C_n$, $K_n$, $K_{r,t}$, $S_n$, and $S_n^+$ to denote a path of order $n$, a cycle of order $n$, a complete graph of order $n$, a complete bipartite graph with two parts of sizes $r$ and $t$, a star of order $n$, and a graph obtained from $S_n$ by adding one extra edge, respectively. A \emph{double star} is a tree obtained by joining the centers of two stars with an edge.
			
			$\bullet$ For graphs $G$ and $H$, let $\overline{G}$ and $G \vee H$ denote their \emph{complement} and \emph{join}, respectively.

		$\bullet$	The diameter of $G$, denoted by $\textup{diam}(G)$, is the maximum distance between any two vertices in $G$.
			
			$\bullet$ A graph $G$ is said to be \emph{$k$-connected} if the resulting graph is still connected and nonempty by removing any $k-1$ vertices from $G$. The \emph{vertex connectivity} (simply  connectivity)  of $G$  is the maximum value of $k$ for which $G$ is  $k$-connected, denoted by $\kappa(G)$.

		
		Below, we introduce some notation specific to friends-and-strangers graphs, which were also introduced by Bangachev \cite{B}. Recalling Definition \ref{d1}, if $\sigma$ and $\tau$ satisfy all the conditions in Definition \ref{d1} (i.e., $\sigma$ and $\tau$ are adjacent), we denote by $\sigma(u')\sigma(v')$ the \emph{$(X,Y)$-friendly swap} that transforms  $\sigma$ into $\tau = (\sigma(u'), \sigma(v')) \circ \sigma$. Furthermore, let $\sigma_0, \sigma_1, \ldots, \sigma_r$ be a sequence of bijections such that each $\sigma_i$ is obtained from $\sigma_{i-1}$ via the $(X,Y)$-friendly swap $\sigma_{i-1}(x'_{2i-1})\sigma_{i-1}(x'_{2i})$, where $1\leq i\leq r$. We  say that  $\Sigma=\sigma_{0}(x'_1)\sigma_{0}(x'_2), \sigma_1(x'_3)\sigma_1(x'_4), \ldots,\sigma_{r-1}(x'_{2r-1})\sigma_{r-1}(x'_{2r})$ is a sequence of $(X,Y)$-friendly swaps transforming $\sigma_0$ into $\sigma_r$. In fact, $\Sigma$ yields a $\sigma_{0}$-$\sigma_r$ path $\sigma_{0}\sigma_{1}\cdots \sigma_{r}$ in $\textup{FS}(X,Y)$. Observe that if a sequence of $(X,Y)$-friendly swaps $\Sigma$ transforms $\sigma_0$ into $\sigma_r$, its reverse sequence, denoted $\textup{rev}(\Sigma)$, is also a sequence of $(X,Y)$-friendly swaps that transforms $\sigma_r$ back into $\sigma_0$.

			\subsection{Exchangeable Pairs}

			First, we introduce the important concept of \emph{exchangeable pairs}, which was first defined by Alon et al. \cite{Al}.
			\begin{definition}[\upshape\cite{Al,B}]\label{d2}
				Suppose that $X$ and $Y$ are two $n$-vertex graphs. A bijection $\sigma : V(X) \longrightarrow V(Y)$ and two distinct vertices $u, v \in V(Y)$ are given. We say that $u$ and $v$ are $(X,Y)$-exchangeable from $\sigma$ if there exists a sequence of $(X,Y)$-friendly swaps that transforms $\sigma$ into $(u,v) \circ \sigma$. Equivalently, $u$ and $v$ are $(X,Y)$-exchangeable from $\sigma$ if $\sigma\sim (u,v)\circ \sigma$.
			\end{definition}
			
			Proposition \ref{p1} and Lemma \ref{l1} below illustrate how exchangeable pairs are used to prove the connectivity of $\textup{FS}(X,Y)$.
			\begin{proposition}[\upshape\cite{Al}]\label{p1}
			Let $X, \widetilde{X}, Y, \widetilde{Y}$  be $n$-vertex graphs such that $X$ is an edge-subgraph of $\widetilde{X}$ and $Y$ is an edge-subgraph of $\widetilde{Y}$, respectively. Then we have the following:
			
			{\rm(i)} if for every edge  $uv\in E(\widetilde{Y})$ and every bijection $\sigma$ satisfying $\sigma^{-1}(u) \sigma^{-1}(v) \in E(X)$, the vertices $u$ and $v$ are $(X,Y)$-exchangeable from $\sigma$, then  the connected components of $\textup{FS}(X,Y)$ and the connected components of $\textup{FS}(X,\widetilde{Y})$ have the same vertex sets; 
			
			{\rm(ii)} if for every edge  $u'v'\in E(\widetilde{X})$ and every bijection $\sigma$ satisfying $\sigma(u') \sigma(v') \in E(Y)$, the vertices $\sigma(u')$ and $\sigma(v')$ are $(X,Y)$-exchangeable from $\sigma$, then   the connected components of $\textup{FS}(X,Y)$ and the connected components of $\textup{FS}(\widetilde{X},Y)$ have the same vertex sets.
			\end{proposition}
			
			\begin{lemma}[\upshape\cite{Al}]\label{l1}
				Let $X$ and $Y$ be $n$-vertex graphs, and suppose that $X$ is connected. Suppose that for all distinct vertices $u, v \in V(Y)$ and every bijection $\sigma$ satisfying $\sigma^{-1}(u)\sigma^{-1}(v) \in E(X)$, the vertices $u$ and $v$ are $(X,Y)$-exchangeable from $\sigma$. Then $\textup{FS}(X,Y)$ is connected.
			\end{lemma}
			
			\subsection{ Wilsonian graphs and almost-Wilsonian graphs}
			Based on Theorem \ref{th1}, Alon et al. defined the Wilsonian graph.
			
			\begin{definition}[\upshape\cite{Al}]\label{d3}
				 We say a graph $G$ on $n\geq4$ vertices is Wilsonian if it is $2$-connected, non-bipartite, and $G\not\in\{ C_n,\theta_0\}$.
			\end{definition}
			
		It is well known that if a graph $G$ satisfies $\delta(G) \geq \frac{|V(G)|}{2}$, then $G$ is $2$-connected.	By Definition \ref{d3}, we immediately have the following result.
			
			\begin{lemma}\label{wl2}
				Let $G$ be a graph on $n\geq4$ vertices. If $\delta(G)>\frac{n}{2}$ or $\min\limits_{uv\notin E(G)}(d_G(u)+d_G(v))\geq n+1$, then $G$ is Wilsonian.
			\end{lemma}
			
		Defant and Kravitz \cite{dc} established the following result on $S_n^+$.
			
				\begin{lemma}[\upshape\cite{dc}]\label{l2}
				Let $Y$ be a graph on $n\geq3$ vertices. Then $\textup{FS}(S_n^+,Y)$ is connected if $Y$ is $2$-connected, $Y\not\cong C_n$ with $n\geq4$, and $Y\not\cong \theta_0$, where $\theta_0$ is shown in Figure \ref{Figure 1}.
			\end{lemma}
			
			Based on Lemma \ref{l2}, Bangachev \cite{B} defined the almost-Wilsonian graph.
			
			\begin{definition}[\upshape\cite{B}]\label{d4}
				We say a graph $G$  on $n\geq3$ vertices is almost-Wilsonian if it is $2$-connected, $G\not\cong C_n$ with $n\geq4$, and $G\not\cong \theta_0$.
			\end{definition}
			
			\subsection{Basic Properties of $\textup{FS}(X,Y)$}
			
			Defant and Kravitz \cite{dc} established some basic properties and results on the graph $\textup{FS}(X,Y)$, all of which will be used in the proof of our  results.
			
			\begin{lemma}[\upshape\cite{dc}]\label{l3}
						Let  $X,Y$ be graphs  on  $n$ vertices. Then  $\textup{FS}(X,Y)$ and $\textup{FS}(Y,X)$ are isomorphic.
				\end{lemma}
				
				\begin{lemma}[\upshape\cite{dc}]\label{l4}
					Let $X, \widetilde{X}, Y, \widetilde{Y}$ be graphs of order $n$.  Then $\textup{FS}(X,Y)$ is a subgraph of $\textup{FS}(\widetilde{X},\widetilde{Y})$ if $X$ is a subgraph of $\widetilde{X}$ and $Y$  is a subgraph of $\widetilde{Y}$. In particular, $\textup{FS}(\widetilde{X},\widetilde{Y})$ is connected if $\textup{FS}(X,Y)$ is connected. 
				\end{lemma}
				
				\begin{lemma}[\upshape\cite{dc}]\label{lem32}
					If both $X$ and $Y$ are bipartite graphs of order $n\geq3$, then $\textup{FS}(X,Y)$ is disconnected.
				\end{lemma}
				
					\begin{lemma}[\upshape\cite{dc}]\label{lem33}
					Let $Y$ be a graph of order $n\geq3$. Then $\textup{FS}(C_n,Y)$ is connected if and only if $\overline{Y}$ is a forest consisting of trees $\mathcal{T}_1,\ldots,\mathcal{T}_r$ such that the greatest common divisor of $|V(\mathcal{T}_1)|,\ldots,|V(\mathcal{T}_{r-1})|$ and $|V(\mathcal{T}_{r})|$ is $1$, where $\overline{Y}$ is the complement of graph $Y$.
				\end{lemma}
				
				Another fundamental result on $K_n$ is stated as follows:
			
			\begin{lemma}[\upshape\cite{g}]\label{g}
				Let $Y$ be a graph of order $n$. Then $\textup{FS}(K_n,Y)$ is connected if and only if $Y$ is connected.
			\end{lemma}
		
		\section{The proof of Theorem \ref{t3}}
		
		Before proving Theorem \ref{t3}, we first establish several key lemmas and a proposition.
		
		\begin{lemma}\label{wl1}
	Let $T$ be a double star with centers $u'$ and $v'$, and let $w', x'$ be two leaves adjacent to $u'$. Let $Y$ be a graph of order $|V(T)|$ with $\{u, v, w, x\} \subseteq V(Y)$, and let $\sigma \in V(\textup{FS}(T,Y))$ satisfy $\sigma(u')=u$, $\sigma(v')=v$, $\sigma(w')=w$, and $\sigma(x')=x$. Let  $\mu \in V(\textup{FS}(T,Y))$ satisfy $\mu(u')=w$, $\mu(v')=x$, $\mu(w')=v$, $\mu(x')=u$, and $\mu(y')=\sigma(y')$ for each $y' \in V(T) \setminus \{u', v', w', x'\}$. If $\{uw,ux,vw,vx\}\subseteq E(Y)$, then  the following three statements hold:
	
	{\rm(i)} $\sigma \sim \mu$;

	{\rm(ii)} $(u,v)\circ\sigma\sim (w,x)\circ\mu$;
	
	{\rm(iii)} $ (w,x)\circ\sigma\sim (u,v)\circ\sigma$.
		\end{lemma}
		\begin{proof}
	{\rm(i)}	Let $\sigma_1=(u,x)\circ\sigma$, $\sigma_2=(v,x)\circ \sigma_1$, and $\sigma_3=(v,w)\circ \sigma_2$. Then $\sigma_3=\mu$ and $$\Sigma_1=\sigma(u')\sigma(x'), \sigma_1(v')\sigma_1(u'), \sigma_2(u')\sigma_2(w') =ux,vx,vw$$ is a sequence of $(T,Y)$-friendly swaps transforming $\sigma$ into $\mu$ since $\{u'w',u'x',u'v'\}\subseteq E(T)$ and $\{ux,vx,vw\}\subseteq E(Y)$.
	  Hence, we have $\sigma \sim \mu$. 
	
	{\rm(ii)} Since $\{u'w',u'x',u'v'\}\subseteq E(T)$ and $\{vw,uw,ux\}\subseteq E(Y)$, $\Sigma_2=vw,uw,ux$ is a sequence of $(T,Y)$-friendly swaps transforming $(u,v)\circ\sigma$ into $(w,x)\circ\mu$, and thus $(u,v)\circ\sigma\sim (w,x)\circ\mu$.
	
	{\rm(iii)} 	Since $\{u'w',u'x',u'v'\}\subseteq E(T)$ and $\{uw,ux,vw,vx\}\subseteq E(Y)$,  we obtain that $$\Sigma_3=uw,vw,vx,ux,uw,vw$$ is a sequence of $(T,Y)$-friendly swaps transforming $(w,x)\circ\sigma$ into $(u,v)\circ\sigma$, and thus $ (w,x)\circ\sigma\sim (u,v)\circ\sigma$.
		
		This completes the proof.
		\end{proof}

		Let $X,Y$ be  graphs on $n$ vertices, and let   $U\subseteq V(X)$.
		For any $\sigma\in V(\textup{FS}(X, Y))$, we write  $\sigma|_{U}$ for the restriction of the mapping $\sigma$ to $U$. Then the following result is obvious.
		
		\begin{proposition}[\upshape\cite{B}]\label{p4}
			Let $X,Y$ be  graphs on $n$ vertices, and let   $U\subseteq V(X)$. Let $\sigma\in V(\textup{FS}(X, Y))$, and let $u,v\in V(Y)$ such that   $\sigma^{-1}(u),\sigma^{-1}(v)\in U$. If $\sigma|_{U} \overset{\scriptscriptstyle \textup{FS}(X[U], Y[\sigma(U)])}{\sim} (u,v)\circ \sigma |_{U}$, then $\sigma \overset{\scriptscriptstyle \textup{FS}(X, Y)}{\sim} (u,v)\circ \sigma$.
		\end{proposition}

		\begin{lemma}\label{bl1}
				Let $T$ be a double star on $n\geq4$ vertices with centers $u'$ and $v'$, and let $Y$ be a non-complete graph on $n$ vertices with $\delta_2(Y)\geq n+1$. Then $\sigma\sim(\sigma(u'),\sigma(v'))\circ \sigma$  for each $\sigma\in V(\textup{FS}(T,Y))$.
		\end{lemma}
		\begin{proof}
			Assume to the contrary that  $\sigma\not\sim(\sigma(u'),\sigma(v'))\circ \sigma$ for some $\sigma\in V(\textup{FS}(T,Y))$. 
			
			Let $u=\sigma(u')$ and $v=\sigma(v')$. Then $uv\notin E(Y)$ since $u'v'\in E(T)$ and $\sigma\not\sim(u,v)\circ \sigma$. Moreover, let $L_{\sigma}=\sigma(N_T(u')\setminus \{v'\})$, $R_{\sigma}=\sigma(N_T(v')\setminus \{u'\})$, $W_{\sigma}=N_Y(u)\cap N_Y(v)$, $Z_{\sigma}=V(Y)\setminus (N_Y[u]\cup N_Y[v])$, $z_{L_{\sigma}}=|Z_{\sigma}\cap L_{\sigma}|$, and $z_{R_{\sigma}}=|Z_{\sigma}\cap R_{\sigma}|$. For convenience, in the rest of the proof, we simply write $L$, $R$, $W$, $Z$, $z_L$ and $z_R$ for $L_{\sigma}$, $R_{\sigma}$, $W_{\sigma}$, $Z_{\sigma}$,  $z_{L_{\sigma}}$, and $z_{R_{\sigma}}$, respectively. 
			
			Clearly, we have $L\cap R=\emptyset$, $V(Y)=\{u,v\}\cup L\cup R$, $Z=(Z\cap L)\cup (Z\cap R)$, $W=(W\cap L)\cup (W\cap R)$, and 
			 $d_Y(u)+d_Y(v)=|N_Y(u)\cup N_Y(v)|+|N_Y(u)\cap N_Y(v)|=(n-|Z|-2)+|W|$. Thus, since   $uv\notin E(Y)$ and $\min_{u_1v_1\notin E(Y)}(d_Y(u_1)+d_Y(v_1))\geq n+1$, 
			  we have \begin{equation}
				|W|-|Z|\geq 3. \label{s1}
			\end{equation}
			
			In what follows, we investigate the properties of $W\cap L$ and $W\cap R$, and state three claims.
			
			\begin{claimnum}\label{claim1}
				If $|W\cap L|\geq2$, then $N_Y(w)\cap L\subseteq Z\cap L$ for each $w\in W\cap L$. If $|W\cap R|\geq2$, then $N_Y(x)\cap R\subseteq Z\cap R$ for each $x\in W\cap R$.
			\end{claimnum} 
			\begin{proof}
				Assume to the contrary that there exist $w\in W\cap L$ and $w_1\in L\cap (N_Y(u)\cup N_Y(v))$ satisfying $ww_1\in E(Y)$.
				
				If $w_1\in W\cap L$, then $Y_1=Y[\{u,v,w,w_1\}]\cong K_4-uv$ and $T_1=T[\{u',v',\sigma^{-1}(w),\sigma^{-1}(w_1)\}] \cong S_4$. By Definition \ref{d3}, $K_4-uv$ is Wilsonian. Hence, $\textup{FS}(T_1,Y_1)$ is connected by Theorem \ref{th1}, which implies that  $\sigma|_{V(T_1)}\overset{\scriptscriptstyle \textup{FS}(T_1, Y_1)}{\sim}(\sigma(u'),\sigma(v'))\circ \sigma|_{V(T_1)}$. By Proposition \ref{p4}, we have $\sigma\sim (\sigma(u'),\sigma(v'))\circ \sigma$, a contradiction.

				If $w_1\notin W\cap L$, then $uw_1 \in E(Y)$ or $vw_1 \in E(Y)$, and there exists $w_2\in (W\cap L)\setminus \{w\}$ since $|W\cap L|\geq2$.
				 Since $\{uw, uw_2, vw, vw_2, ww_1\} \subseteq E(Y)$, $Y_2=Y[\{u,v,w,w_1,w_2\}]$ is Wilsonian. On the other hand, $T_2=T[\{u',v',\sigma^{-1}(w),\sigma^{-1}(w_1),\sigma^{-1}(w_2)\}]\cong S_5$. Thus $\textup{FS}(T_2,Y_2)$ is connected by Theorem \ref{th1}, which implies that  $\sigma|_{V(T_2)}\overset{\scriptscriptstyle \textup{FS}(T_2, Y_2)}{\sim}(\sigma(u'),\sigma(v'))\circ \sigma|_{V(T_2)}$. By Proposition \ref{p4}, we have $\sigma\sim (\sigma(u'),\sigma(v'))\circ \sigma$, a contradiction.
				
				Therefore, $N_Y(w)\cap L\subseteq Z\cap L$ for each $w\in W\cap L$ if $|W\cap L|\geq2$.
				
				If $|W\cap R| \ge 2$, then by a similar argument, we have that $N_Y(x)\cap R \subseteq Z\cap R$ for each $x \in W\cap R$.
				
				This  completes the proof of Claim \ref{claim1}.
			\end{proof}
			
			\begin{claimnum}\label{claim2}
		 $\Delta(Y[W\cap L, W\cap R])\leq1$.
		\end{claimnum} 
			
			\begin{proof}
				Assume to the contrary that $\Delta(Y[W\cap L, W\cap R])\geq2$. Then there exists $w\in W$ satisfying $d_{Y[W\cap L, W\cap R]}(w)\geq2$.
				
				If $w\in W\cap L$, then there exist two distinct vertices $x_1,x_2\in W\cap R$ such that $wx_1,wx_2\in E(Y)$. Thus we have $\{uw,ux_1,ux_2,vw,vx_1,vx_2,wx_1,wx_2\}\subseteq E(Y)$ and $\{u'v',u'\sigma^{-1}(w),v'\sigma^{-1}(x_1),v'\sigma^{-1}(x_2)\}\subseteq E(T)$. By direct inspection, the sequence of $(T,Y)$-friendly swaps
				$$uw,vw,wx_1,vx_1,ux_1,vx_2,ux_2,uw,wx_2,wx_1,vx_2,vx_1,ux_1$$
				exchanges $u$ and $v$ from $\sigma$, which contradicts $\sigma\not\sim(u,v)\circ \sigma$.
				
				If $w \in W \cap R$, we can obtain a contradiction by a similar argument.
				
				This  completes the proof of Claim \ref{claim2}.
			\end{proof}
			
			\begin{claimnum}\label{claim3}
			$\min\{|W\cap L|,|W\cap R|\}\leq1$.
			\end{claimnum}  
			
			\begin{proof}
				Assume to the contrary that $|W\cap L|\geq2$ and $|W\cap R|\geq2$. By Claim \ref{claim2}, for each $w \in W \cap L$, there exists $x_0 \in W \cap R$ satisfying $wx_0 \notin E(Y)$, and for each $x \in W \cap R$, there exists $w_0 \in W \cap L$ satisfying $xw_0 \notin E(Y)$.

				By Claim \ref{claim1}, we have $N_Y(w)\subseteq \{u,v\}\cup (Z\cap L)	\cup R$ for each $w \in W \cap L$. Thus, 		
				by Claim \ref{claim2}, we obtain \begin{align}
					d_Y(w)\leq 2+z_L+(|R|-|W\cap R|+1).\label{bs1}
				\end{align}
				
				Similarly, for each $x\in W \cap R$,  we have \begin{align}
					d_Y(x)\leq 2+z_R+(|L|-|W\cap L|+1).\label{bs2}
				\end{align}

				  By \eqref{s1}, \eqref{bs1}, \eqref{bs2}, and the fact that $wx_0,xw_0\notin E(Y)$, we have \begin{align*}
				  n+1\leq d_Y(w)+d_Y(x_0)\leq n+4+|Z|-|W|\leq n+1
				  \end{align*} and $$ n+1\leq d_Y(w_0)+d_Y(x)\leq n+4+|Z|-|W|\leq n+1,$$
				  which implies that $d_Y(w)+d_Y(x_0)= d_Y(w_0)+d_Y(x)= n+1$, $d_Y(w)= 2+z_L+(|R|-|W\cap R|+1)$ for each $w \in W \cap L$, and 	$d_Y(x)= 2+z_R+(|L|-|W\cap L|+1)$ for each $x \in W \cap R$. Therefore, we have
				  that $|W|-|Z|=3$, $Y[W\cap L, W\cap R]\cong |W\cap L|K_2$, $ww_3\in E(Y)$ for all $w_3\in (Z\cap L)\cup (R\setminus W)$ and  $w\in W \cap L$, and 
			   $xx_3\in E(Y)$ for all $x_3\in (Z\cap R)\cup (L\setminus W)$ and  $x \in W \cap R$.
				
				Since $|W\cap L|\geq2$ and $|W\cap R|\geq2$, we have $z_L+z_R=|Z|=|W|-3=|W\cap L|+|W\cap R|-3\geq1$. Without loss of generality, we assume that $z_L\geq1$ and $z\in Z\cap L$. Let $w_4,w_5\in W\cap L$, $x_4\in W\cap R$ with $w_4x_4\in E(Y)$. Then we have $\{zw_4,zw_5,zx_4,w_4x_4,uw_4,uw_5,ux_4,vw_4,vw_5,vx_4\}\subseteq E(Y)$ and $\{u'\sigma^{-1}(w_4),u'\sigma^{-1}(w_5),u'\sigma^{-1}(z), \\ u'v',v'\sigma^{-1}(x_4)\}\subseteq E(T)$. By  inspection, the sequence of $(T,Y)$-friendly swaps
				$$uw_4,vw_4,vw_5,uw_5,uw_4,w_4z,w_5z,vw_5,ux_4,vx_4,x_4z,w_4z,w_4x_4,vx_4,ux_4$$
				exchanges $u$ and $v$ from $\sigma$, which contradicts $\sigma\not\sim(u,v)\circ \sigma$.
				
				This  completes the proof of Claim \ref{claim3}.
			\end{proof}
			
			By \eqref{s1}, we have $|W| \geq 3$. Combining this with Claim \ref{claim3}, without loss of generality, we may assume that $|W \cap L| \geq 2$ and $|W \cap R| \leq 1$. 
			
			Let  $w_4,w_5\in W\cap L$. Then $w_4w_5\notin E(Y)$ by Claim \ref{claim1}, and thus $d_Y(w_4)+d_Y(w_5)\geq n+1$. Moreover, by Claim \ref{claim1}, we have $|N_Y(w_4)\cap L|\leq z_L$ and $|N_Y(w_5)\cap L|\leq z_L$. Then \begin{align}
				|N_Y(w_4)\cap N_Y(w_5)\cap R| &\geq | N_Y(w_4)\cap R|+| N_Y(w_5)\cap R|-|R|\nonumber\\ &\geq (n+1-2(2+z_L))-|R| \nonumber\\&=|L|-2z_L-1.\label{s2}
			\end{align}
			Now we complete the proof by considering the following three cases. 
			 
			\textbf{Case 1.} $|W \cap R| =0$.
			
			By \eqref{s1}, we have $|W|-|Z|=|W\cap L|-z_L-z_R\geq3$. Thus, by \eqref{s2}, we obtain that 
			$$|N_Y(w_4)\cap N_Y(w_5)\cap R|\geq |L|-2z_L-1\geq|W\cap L|-z_L-1\geq z_R+2\geq2.$$
			
			 Let $\mu\in V(\textup{FS}(T,Y))$ such that $\mu (u')=w_4,\mu (v')=w_5, \mu (\sigma^{-1}(w_4))=v$, $\mu (\sigma^{-1}(w_5))=u$ and $\mu (y')=\sigma (y')$ for each $y'\in V(T)\setminus \{u',v',\sigma^{-1}(w_4),\sigma^{-1}(w_5)\}$. Then  $\sigma\sim \mu$ and $(u,v)\circ \sigma\sim (w_4,w_5)\circ \mu$ by Lemma \ref{wl1} and $\{uw_4,uw_5,vw_4,vw_5\}\subseteq E(Y)$, which implies that $\mu\not\sim (\mu(u'),\mu(v'))\circ\mu$ since $\sigma\not\sim (u,v)\circ \sigma$. Thus, $\mu$ satisfies Claim \ref{claim3}, say, $\min\{|W_{\mu}\cap L_{\mu}|,|W_{\mu}\cap R_{\mu}|\}\leq1$.
			
			  On the other hand, we have $\{u,v\}\subseteq W_{\mu}\cap L_{\mu}$ since $W_{\mu}=N_Y(w_4)\cap N_Y(w_5)$ and $\{\sigma^{-1}(w_4),\sigma^{-1}(w_5)\}\subseteq N_T(u')$. Moreover, $|W_{\mu}\cap R_{\mu}|=|N_Y(w_4)\cap N_Y(w_5)\cap R|\geq2$ since $R_{\mu}=R$. Hence, $\min\{|W_{\mu}\cap L_{\mu}|,|W_{\mu}\cap R_{\mu}|\}\geq 2$, which contradicts  $\min\{|W_{\mu}\cap L_{\mu}|,|W_{\mu}\cap R_{\mu}|\}\leq1$.
			  
			\textbf{Case 2.} $|W \cap R| =1$ and $|W \cap L| \geq 3$.
			
			Without loss of generality, let $W \cap R=\{x_5\}$. Then, by Claim \ref{claim2}, there exist two distinct vertices $w_6,w_7\in V(Y)$ such that $w_6x_5,w_7x_5\notin E(Y)$. Thus, by \eqref{s1}, we have \begin{align*}
				|N_Y(w_6)\cap N_Y(w_7)\cap R| \geq& | N_Y(w_6)\cap R|+| N_Y(w_7)\cap R|-(|R|-1)\\ \geq& |L|-2z_L  \geq |W\cap L|-z_L\geq |W|-|Z|-1\geq2.
			\end{align*}
			By an argument similar to that in Case 1, we also obtain a contradiction.
			
			\textbf{Case 3.} $|W \cap R| =1$ and $|W \cap L|=2$.
			
			Without loss of generality, let $W \cap R=\{x_5\}$ and $W \cap L=\{w_4,w_5\}$. By \eqref{s1}, we have $Z=\emptyset$. If $|L|\geq3$, then $|N_Y(w_4)\cap N_Y(w_5)\cap R|\geq2$ by \eqref{s2}. 	By an argument similar to that in Case 1, we also obtain a contradiction. Hence,  we have $L=\{w_4,w_5\}$.
			
			Since $|L|=2$, $w_4w_5\notin E(Y)$ and $\delta_2(Y)\geq n+1$, we obtain $|N_Y(w_4)\cap R|+| N_Y(w_5)\cap R|\geq (n+1)-4=|R|+1$, which implies that $|N_Y(w_4)\cap N_Y(w_5)\cap R|\geq1$. 
			
		We claim that $|N_Y(w_4)\cap N_Y(w_5)\cap R|=1$. Otherwise,	 $|N_Y(w_4)\cap N_Y(w_5)\cap R|\geq2$, we also obtain a contradiction 	by an argument similar to that in Case 1. Hence, we may assume that $N_Y(w_4)\cap N_Y(w_5)\cap R=\{y\}$. By Claim \ref{claim2}, $y\neq x_5$,  and thus $y\notin W$. As $Z=\emptyset$, this  implies that $y$ is adjacent to exactly one of $u$ and $v$.
			
			\textbf{Subcase 3.1.} $uy\in E(Y)$ and $vy\notin E(Y)$.
			
			Let $Y^*=Y-\{u,w_4,w_5\}$. Then we claim that $v$ and $y$ are in the same connected component of $Y^*$. Otherwise,  $Y^*$ has  two connected components $H_1$ and $H_2$  such that $v\in V(H_1)$ and $y\in V(H_2)$, and thus  $d_Y(y)\leq |V(H_2)|+2$ and $d_Y(v)\leq |V(H_1)|+1$ since $uv\notin E(Y)$, which implies that $d_Y(y)+d_Y(v)\leq |V(H_1)|+|V(H_2)|+3\leq n$,  contrary to the fact that  $\min_{u_1v_1\notin E(Y)}(d_Y(u_1)+d_Y(v_1))\geq n+1$.  Therefore, there exists a path $(v=)v_0 v_1 \cdots v_k(= y)$ from $v$ to $y$ in $Y^*$, where $k\geq2$ and $v_i\in R$ for each $i\in \{1,\ldots,k\}$.

			Since $v_{i-1}v_i\in E(Y)$  and $v'\sigma^{-1}(v_i)\in E(X)$ for each $i\in \{1,\ldots,k\}$, $$\Sigma_1=v_0v_1,v_1v_2,\ldots,v_{k-1}v_k$$ is a sequence of $(T,Y)$-friendly swaps transforming $\sigma$ into some bijection $\sigma_1\in V( \textup{FS}(T,Y))$, where $\sigma_1(u')=u, \sigma_1(v')=y,\sigma_1(\sigma^{-1}(w_4))=w_4$ and $\sigma_1(\sigma^{-1}(w_5))=w_5$.
			Let $T_3=T[\{u',v',\sigma^{-1}_1(w_4), \sigma^{-1}_1(w_5)\}]$ and $Y_3=Y[\{u,y,w_4,w_5\}]$. Then
			 $T_3\cong S_4$, $Y_3\cong K_4-w_4w_5$. By  Theorem \ref{th1} and Proposition \ref{p4}, there exists a sequence of $(T,Y)$-friendly swaps $\Sigma_2$ transforming $\sigma_1$ into $(w_4,w_5)\circ \sigma_1$. Hence, $$\Sigma_1,\Sigma_2,rev(\Sigma_1)$$ is  a sequence of $(T,Y)$-friendly swaps $\sigma$ into $(w_4,w_5)\circ \sigma$. By $w_4,w_5\in L$ and (iii) of Lemma \ref{wl1}, we have $(w_4,w_5)\circ\sigma\sim (u,v)\circ\sigma$, which implies that $\sigma\sim (u,v)\circ\sigma$, a contradiction.
			
			\textbf{Subcase 3.2.} $vy\in E(Y)$ and $uy\notin E(Y)$.
			
		Since $\{u'\sigma^{-1}(w_4),u'\sigma^{-1}(w_5),u'v'\}\subseteq E(T)$ and $\{uw_4,uw_5,vw_4,vw_5\}\subseteq E(Y)$, $$\Sigma_3=uw_4,vw_4,vw_5,uw_5,uw_4,vw_4$$ is a sequence of $(T,Y)$-friendly swaps transforming $\sigma$ into $(u,v)\circ (w_4,w_5)\circ \sigma$.
			
			Similarly to Subcase 3.1, there exists a path $(u=)u_0 u_1 \cdots u_k(= y)$ from $u$ to $y$ in $Y-\{v,w_4,w_5\}$, where $k\geq2$ and $u_i\in R$ for each $i\in \{1,\ldots,k\}$. Then $$\Sigma_4=u_0u_1,u_1u_2,\ldots,u_{k-1}u_k$$ is a sequence of $(T,Y)$-friendly swaps transforming $(u,v)\circ (w_4,w_5)\circ \sigma$ into some bijection $\sigma_2\in V(\textup{FS}(T,Y))$, where $\sigma_2(u')=v, \sigma_2(v')=y,\sigma_2(\sigma^{-1}(w_4))=w_5$ and $\sigma_2(\sigma^{-1}(w_5))=w_4$. Furthermore,  there exists a sequence of $(T,Y)$-friendly swaps $\Sigma_5$ transforms $\sigma_2$ into $(w_4,w_5)\circ \sigma_2$ by Theorem \ref{th1} and Proposition \ref{p4} with $U=\{u',v',\sigma^{-1}(w_4),\sigma^{-1}(w_5)\}$.  Hence, $$\Sigma_3,\Sigma_4, \Sigma_5,rev(\Sigma_4)$$ is  a sequence of $(T,Y)$-friendly swaps transforming $\sigma$ into $(u,v)\circ \sigma$, a contradiction.
			
			Combining the above arguments, we complete the proof.
		\end{proof}

		Using Lemma \ref{bl1}, we provide a sufficient condition for the connectivity of $\textup{FS}(T,Y)$, where $T$ is a double star.

		\begin{theorem}\label{wp1}
			Let $T$ be a double star on $n\geq4$ vertices, and $Y$ be a non-complete graph on $n$ vertices. If $\delta_2(Y)\geq n+1$, then $\textup{FS}(T,Y)$ is connected.
		\end{theorem}
		\begin{proof}
			Without loss of generality, let $u'$ and $v'$ be the centers of double star $T$. Then Lemma \ref{bl1} holds.
			
			Let $T^*$ be the graph obtained from $T$ by adding all edges $u'r'$ for $r' \in N_T(v')\setminus \{u'\}$. Then $\textup{FS}(S_n,Y)$ is connected by Lemma \ref{wl2} and Theorem \ref{th1},  and thus
			$\textup{FS}(T^*,Y)$ is connected  by Lemma \ref{l4}. By (ii) of  Proposition \ref{p1}, it suffices to prove that $\phi\overset{\scriptscriptstyle \textup{FS}(T, Y)}{\sim} (\phi(u'),\phi(r'))\circ \phi$ for each edge  $u'r'$ and every bijection $\phi$ satisfying $\phi(u') \phi(r') \in E(Y)$.
			
			By Lemma \ref{bl1}, we have $\phi\overset{\scriptscriptstyle \textup{FS}(T, Y)}{\sim}(\phi(u'),\phi(v'))\circ \phi$. Since $\phi(u')\phi(r')\in E(Y)$ and $v'r'\in E(T)$, we have that $(\phi(u'),\phi(v'))\circ \phi$ and $(\phi(u'),\phi(r'))\circ(\phi(u'),\phi(v'))\circ \phi$ are adjacent in $\textup{FS}(T, Y)$.

			Let $\tau=(\phi(u'),\phi(r'))\circ(\phi(u'),\phi(v'))\circ \phi$. Then, Using Lemma \ref{bl1} again, we have $\tau\overset{\scriptscriptstyle \textup{FS}(T, Y)}{\sim} (\tau(u'),\tau(v'))\circ \tau$. Clearly, $(\tau(u'),\tau(v'))\circ \tau=(\phi(u'),\phi(r'))\circ \phi$. Therefore,  we conclude that  $\phi\sim (\phi(u'),\phi(r'))\circ \phi$, which implies that $\textup{FS}(T,Y)$ is connected.
			
			Combining the above arguments, we complete the proof.
		\end{proof}
		
		The following lemma bridges local connectivity to the connectivity of the whole graph, the proof of which is inspired by Defant et al. (see Lemma 16 in \cite{dc2}).
		
		\begin{lemma}\label{wl3}
		Let $X,Y$ be graphs on $n\geq2$ vertices with $X$ connected, and let $H$ be a connected subgraph of $X$ on $m\geq2$ vertices. If $\textup{FS}(H,Y[U_m])$ is connected for each $m$-element set $U_m\subseteq V(Y)$, then $\textup{FS}(X,Y)$ is connected.
		\end{lemma}
		\begin{proof}
			Since $X$ is connected, we can start from $H$ and add the remaining vertices one by one, each time attaching a new vertex to the existing graph via an edge, to obtain $H_m = H, H_{m+1}, \ldots, H_n$, where $H_i$ is obtained from $H_{i-1}$ by adding a leaf $v'_i$ and an edge $v'_i u'_i$ for $m+1\leq i \leq n$,  and $H_n$ is a spanning subgraph of $X$ (the vertices $u'_{m+1},u'_{m+2},\ldots,u'_{n}$  are not required to be distinct).
			
			We prove by induction on $i$ that $\textup{FS}(H_i,Y[U_i])$ is connected for each $m\leq i\leq n$ and each $i$-element set $U_i\subseteq V(Y)$. The base case $i=m$  follows directly from the given condition.
			
			Suppose $i>m$ and the statement holds for $i-1$.
			
			Let $V_y=\{\sigma\in V(\textup{FS}(H_i,Y[U_i])): \sigma (v'_i)=y\}$ for each $y\in U_i$. Then $V(\textup{FS}(H_i,Y[U_i]))=\bigcup_{y\in U_i} V_y$. 
			By the induction hypothesis, 
			 $\textup{FS}(H_i,Y[U_i])[V_y]\cong \textup{FS}(H_{i-1},Y[U_i\setminus\{y\}])$ is connected for each $y\in U_i$. Then $Y[U_i\setminus\{y\}]$ is connected for each $y\in U_i$ by Lemma \ref{l4} and Lemma \ref{g}, and thus $Y[U_i]$ is connected.
			 
			 Let $y_1,y_2\in U_i$ with $y_1y_2\in E(Y[U_i])$, and let $\sigma\in V_{y_1}$ satisfying $\sigma(u'_i)=y_2$. Then $(y_1,y_2)\circ\sigma\in V_{y_2}$, and $\sigma$ and $(y_1,y_2)\circ\sigma$ are adjacent in $\textup{FS}(H_i,Y[U_i])$ since  $y_1y_2\in E(Y[U_i])$ and $v'_i u'_i\in E(H_i)$, which implies that $V_{y_1}$ and $V_{y_2}$ are in the same connected component of $\textup{FS}(H_i,Y[U_i])$ since  $\textup{FS}(H_i,Y[U_i])[V_y]$ is connected for each $y\in U_i$. 
			 Combining this and the connectivity of $Y[U_i]$, we conclude that $\textup{FS}(H_i,Y[U_i])$ is connected.
			 
			 This completes the induction.
		\end{proof}
		
		By Lemma \ref{wl3}, we have the following corollary immediately.
		
		\begin{corollary}\label{c4}
			Let $X,Y$ be connected graphs on $n\geq3$ vertices, and let $x'_0\in V(X)$. If  $\textup{FS}(X-\{x'_0\},Y-\{y\})$ is connected for each $y\in V(Y)$, then  $\textup{FS}(X,Y)$ is connected. Symmetrically, if  $\textup{FS}(X-\{x'\},Y-\{y_0\})$ is connected for a fixed $y_0\in V(Y)$ and each $x'\in V(X)$, then  $\textup{FS}(X,Y)$ is connected.
		\end{corollary}
		
		We now present the proof of Theorem \ref{t3}.
		
		\begin{proof}[\textbf{Proof of Theorem \ref{t3}}]
			By Lemma \ref{g}, $\textup{FS}(X,Y)$ is connected if $Y\cong K_n$. Next, we assume that $Y\not\cong K_n$. Then $\delta_2(Y)=\min_{uv\notin E(Y)}(d_Y(u)+d_Y(v))$ exists. 
			
			Let  $m=2n+1-\delta_2(Y)$. Then $m\geq 2n+1-(2n-4)=5$. 
			
			For each edge $u'v'\in E(X)$ satisfying $|N_X(u')\cup N_X(v')|\geq m$,  $X$ contains an $m$-vertex double star $T$ with centers $u'$ and $v'$ as a subgraph. On the other hand,  for each $m$-element set $U_{m}\subseteq V(Y)$, we have $$\delta_2(Y[U_m])\geq \delta_2(Y)-2(n-m)=m+1.$$ Hence, by Theorem \ref{wp1} and Lemma \ref{g}, $\textup{FS}(T,Y[U_m])$ is connected for each $m$-element set $U_{m}\subseteq V(Y)$. Therefore, $\textup{FS}(X,Y)$ is connected by Lemma \ref{wl3}.
		\end{proof}

		

		\section{The proof of Theorem \ref{t1}}
		
		Before formally proving Theorem \ref{t1}, we first provide a lower bound on $\Delta_2(G)$ in terms of $d_1(G)+d_2(G)$, where $\Delta_2(G)=\max_{xy\in E(G)}|N_G[x]\cup N_G[y]|$.
		
		\begin{lemma}\label{wl4}
			Let $G$ be a connected graph on $n\geq3$ vertices with $\delta(G)\leq \frac{n}{2}$. Then $\Delta_2(G)\geq \lceil \frac{2(d_1(G)+d_2(G)+2)}{3} \rceil$.
		\end{lemma}
		\begin{proof}
			 For convenience, we write $\Delta_2(G)=\Delta_2$, $d_1(G)=d_1$, and $d_2(G)=d_2$. Since $\delta(G)\leq \frac{n}{2}$ and $n\geq3$, we have $G\not\cong K_n$, which implies that $\textup{diam}(G)\geq2$. We complete the proof by considering the following two cases. 
			 
			 \textbf{Case 1.} $\textup{diam}(G)\geq3$.
			 
			Since $\textup{diam}(G)\geq3$, there exists a shortest path $v_0v_1v_2v_3$ of length $3$. Then $(N_G[v_0]\cap N_G[v_1])\cap (N_G[v_2]\cap N_G[v_3])=\emptyset$ and $(N_G[v_0]\cap N_G[v_1])\cup (N_G[v_2]\cap N_G[v_3])\subseteq  N_G[v_1]\cup N_G[v_2]$, and thus \begin{align}
			 	|N_G[v_1]\cup N_G[v_2]|\geq |N_G[v_0]\cap N_G[v_1]|+|N_G[v_2]\cap N_G[v_3]|.\label{s3}
			 \end{align}
			  Moreover, for each $i\in\{0,2\}$, we have \begin{align}
			  	|N_G[v_i]\cap N_G[v_{i+1}]|=|N_G(v_i)\cap N_G(v_{i+1})|+2\geq d_G(v_i)+d_G(v_{i+1})-\Delta_2+2.\label{s4}
			  \end{align} Combining \eqref{s3} and \eqref{s4}, we obtain $$\Delta_2\geq |N_G[v_1]\cup N_G[v_2]|\geq |N_G[v_0]\cap N_G[v_1]|+|N_G[v_2]\cap N_G[v_3]|\geq \sum\nolimits_{j=0}^{3}d_G(v_j)-2\Delta_2+4.$$
			  Hence, $3\Delta_2\geq \sum_{j=0}^{3}d_G(v_j)+4\geq 2(d_1+d_2+2)$. Since $\Delta_2$ is an integer, we conclude that $\Delta_2\geq \lceil \frac{2(d_1+d_2+2)}{3} \rceil$.
			  
			  \textbf{Case 2.} $\textup{diam}(G)=2$.
			  
			   Let $v\in V(G)$ satisfying $d_G(v)=d_1$, $U=N_G(v)$, $W=V(G)\setminus N_G[v]$, and $r=\Delta_2-d_1-1$. Then $|U|=d_1$,  $|W|=n-d_1-1$, and $r\geq0$.

			    Firstly, we show $ |N_G(u)\cap W|\leq r$ for each $u\in U$. 
			    Clearly, for each $u\in U$, we have \begin{align}
			  	\Delta_2\geq |N_G[u]\cup N_G[v]|=d_1+1+|N_G(u)\cap W|.\label{s5}
			  \end{align}
			  Combining $r=\Delta_2-d_1-1$ and \eqref{s5}, we obtain $ |N_G(u)\cap W|\leq r$.
			  
			  Secondly, we show $|N_G(w)\cap U|\geq 2d_2-d_1-2r+1$ for each $w\in W$.   Since $\textup{diam}(G)=2$, for each $w\in W$,  there exists $x\in U\cap N_G(w)$. Clearly, $(N_G[x]\cap N_G[v])\cap (N_G[w]\cap W)=\emptyset$ and $(N_G[x]\cap N_G[v])\cup (N_G[w]\cap W)\subseteq  N_G[x]\cup N_G[w]$. Since $d_G(v)=d_1$, we have $d_G(x)\geq d_2$, and thus \begin{align}
			  	\Delta_2&\geq |N_G[x]\cup N_G[w]|\nonumber\\&\geq |N_G[x]\cap N_G[v]|+| N_G[w]\cap W|\nonumber\\&=(d_G(x)+1-|N_G(x)\cap W|)+(d_{G[W]}(w)+1)\nonumber\\&\geq d_2+d_{G[W]}(w)+2-|N_G(x)\cap W|.\label{s6}
			  \end{align}
			  Combining $r=\Delta_2-d_1-1$, $ |N_G(x)\cap W|\leq r$,  and \eqref{s6}, we have $$d_{G[W]}(w)\leq \Delta_2+|N_G(x)\cap W|-d_2-2\leq2r+d_1-d_2-1,$$
			  which implies that \begin{align}
			  |N_G(w)\cap U|=d_G(w)-d_{G[W]}(w)\geq 2d_2-d_1-2r+1.\label{s7}
			  \end{align}
			  
			  Finally, we show  $\Delta_2\geq \lceil \frac{2(d_1+d_2+2)}{3} \rceil$. Otherwise, 
			   $\Delta_2< \lceil \frac{2(d_1+d_2+2)}{3} \rceil$, then $3\Delta_2\leq 2(d_1+d_2)+3$ since $\Delta_2$ is an integer, and thus \begin{align}
			  	3r\leq 2d_2-d_1\label{s8}
			  \end{align}
			  as $\Delta_2=r+d_1+1$. Combining \eqref{s7} and \eqref{s8}, we obtain $|N_G(w)\cap U|\geq r+1$  for each $w\in W$. 
			  
			  Since $n\geq 2d_1$,  we next consider the following two cases and obtain a contradiction in each.
			  
			  If $n\geq 2d_1+1$, then $|W|=n-d_1-1\geq d_1$. Since $|W|\geq d_1$, $ |N_G(u)\cap W|\leq r$ for each $u\in U$, and $|N_G(w)\cap U|\geq r+1$ for each $w\in W$, we have $$d_1(r+1)\leq |W|(r+1)\leq|E(G[U,W])|\leq |U|r= d_1r,$$ a contradiction.
			  
			  If $n= 2d_1$, then $|W|=d_1-1$. Similarly, by \eqref{s7}, we have $$(d_1-1)(2d_2-d_1-2r+1)\leq |E(G[U,W])|\leq d_1r,$$ then $(d_1-1)(2d_2-d_1+1)\leq (3d_1-2)r\leq (3d_1-2)\frac{2d_2-d_1}{3}$ by \eqref{s8}, and thus $2d_2\geq 4d_1-3$. However, since $G\not\cong K_n$, we have $d_2\leq n-2=2d_1-2$,  contradicts $2d_2\geq 4d_1-3$.
			  
			  Combining the above arguments, we complete the proof of Case 2.
			  
			  Combining Case 1 and Case 2, we complete the proof.
		\end{proof}
		
		The following lemma is motivated by Bangachev (see Lemma 4.1 of \cite{B}).
		
		\begin{lemma}\label{wl5}
			Let $G$ be a graph on $n$ vertices, and let $Q\subseteq V(G)$ with $|Q|\geq6$ and  $F=G[Q]$. Suppose $2|Q|+3\delta(G)\geq 3n+1$. Then  the following three statements hold:
			
				{\rm(i)} If $F$ is disconnected, then $F$ has exactly two connected components $H_1$ and $H_2$,  both of which are Wilsonian and have at most $n-\delta(G)-1$ vertices.
			
				{\rm(ii)} If $F$ is $2$-connected, then $F$ is almost-Wilsonian.
			
				{\rm(iii)} If $F$ is connected and $v$ is a cut vertex of $F$, then $F-\{v\}$  has exactly two connected components $H_3$ and $H_4$, and $$|Q|+\delta(G)-n\leq |V(H_i)|\leq n-\delta(G)-1, \ \delta(H_i)\geq\frac{|V(H_i)|}{2}$$ for each $i\in\{3,4\}$. Furthermore, if  $H_i$ is bipartite for some $i\in\{3,4\}$, then there exists an integer $r\geq2$ such that $H_i\cong K_{r,r}$ with $2r=n-\delta(G)-1$ and $3r +2=|Q|$, and $F[V(H_i)\cup \{v\}]$ is  Wilsonian; if $H_i$ is non-bipartite, then $\textup{FS}(S_{|V(H_i)|}, H_i)$ is connected, and, provided $v$ is adjacent to at least two vertices of $H_i$, $F[V(H_i)\cup \{v\}]$ is Wilsonian.
		\end{lemma}
		\begin{proof}
			Clearly, $n-\delta(G)\leq \frac{2|Q|-1}{3}$ since $2|Q|+3\delta(G)\geq 3n+1$. Thus we have \begin{align}
				\delta(F)\geq\delta(G)-(n- |Q|)\geq \frac{|Q|+1}{3},\label{s9}
			\end{align} which implies that $F$ has at most two connected components. Next, we prove (i), (ii), and (iii) by considering the following three cases, respectively.
			
			\textbf{Case 1.} $F$ is disconnected.
			
			Then $F$ has exactly two connected components $H_1$ and $H_2$. Thus,  for each $j\in \{1,2\}$, we have $|V(H_j)|\leq n-\delta(G)-1$ since each vertex in $G$ is non-adjacent to at most $n-\delta(G)-1$ vertices, which implies
			\begin{align*}
			2\delta(H_j)-|V(H_j)|&\geq2(|Q|+\delta(G)-n)-(n-\delta(G)-1)=2|Q|+3\delta(G)-3n+1\geq2
			\end{align*}
			since $\delta(H_j)\geq \delta(F)\geq \delta(G)-(n-|Q|)$ and  $2|Q|+3\delta(G)\geq 3n+1$. By Lemma \ref{wl2}, $H_j$ is Wilsonian. 
			This proves (i).
			
			\textbf{Case 2.} $F$ is $2$-connected.
			
			 By \eqref{s9} and $|Q|\geq6$, we have $\delta(F)>2$, and thus $F\notin \{C_{|Q|},\theta_0\}$, which implies that $F$ is almost-Wilsonian. This proves (ii).
			 
			\textbf{Case 3.} $F$ is connected and $v$ is a cut vertex of $F$.
			
		 By \eqref{s9}, each connected component of $F-\{v\}$ has at least $\frac{|Q|+1}{3}$ vertices, which implies that $F-\{v\}$  has exactly two connected components $H_3$ and $H_4$. Clearly, for each $i\in\{3,4\}$, we have $|V(H_i)|\leq n-\delta(G)-1$. On the other hand, since $|Q|\geq \frac{3n-3\delta(G)+1}{2}$, we have \begin{align}
			\delta(H_i)\geq \delta(F)-1\geq \delta(G)-(n-|Q|
			)-1\geq \frac{n-\delta(G)-1}{2}\geq \frac{|V(H_i)|}{2}.\label{s10}
			\end{align} Hence, $|Q|+\delta(G)-n\leq \delta(H_i)+1\leq |V(H_i)|\leq n-\delta(G)-1$.
			
			If $H_i$ is bipartite, then there exist two integers $r,s$ such that $r\leq s$ and the two parts of $H_i$ have sizes $s$ and $r$, respectively. Since $\delta (H_i)\leq r$ and \eqref{s10}, we have $\frac{s+r}{2}=\frac{|V(H_i)|}{2}\leq\delta (H_i)\leq r$, which implies that $s=r$ and  $H_i\cong K_{r,r}$. As $\frac{|V(H_i)|}{2}=\delta (H_i)$, we obtain $\delta(F)-1=\delta(G)-(n-|Q|)-1= \frac{n-\delta(G)-1}{2}= \frac{|V(H_i)|}{2}=r$. Hence, we have $\delta(F)=r+1$, $2r=n-\delta(G)-1$ and $3r +2=|Q|$. Since $H_i\cong K_{r,r}$ and $\delta(F)=r+1$, we have that $v$ adjacent to each vertex of $H_i$, which implies that $F[V(H_i)\cup \{v\}]$ is  Wilsonian.
			
		If $H_i$ is non-bipartite and $|V(H_i)|\geq 4$, then  by \eqref{s10}, $H_i\notin \{\theta_0, C_{|V(H_i)|}\}$ and $H_i$ is $2$-connected, and thus  $\textup{FS}(S_{|V(H_i)|},H_i)$ is connected by Theorem \ref{th1}. If $H_i$ is non-bipartite and $|V(H_i)|\leq 3$, then $H_i\cong K_3$, and thus  $\textup{FS}(S_{|V(H_i)|},H_i)$ is connected by Lemma \ref{g}. Furthermore, if  $H_i$ is non-bipartite and $v$ is adjacent to at least two vertices of $H_i$, then $F[V(H_i)\cup \{v\}]$ is Wilsonian by \eqref{s10} and direct  inspection.
		
		Combining the above arguments, we complete the proof of (iii).
		\end{proof}
		
		Now we can begin the proof of Theorem \ref{t1}.  First, we give the proof for its boundary case.
		
		\begin{theorem}\label{wt1}
			Let $X,Y$ be graphs on $n\geq3$ vertices. If $\delta(Y)\geq \delta(X)>\frac{n}{2}$ and $2\delta(X)+3\delta(Y)=3n-1$, then  $\textup{FS}(X,Y)$ is connected.
		\end{theorem}
		\begin{proof}
			Since  $\delta(Y)\geq \delta(X)>\frac{n}{2}$, both $X$ and $Y$ are connected. By Lemma \ref{g},  if $Y\cong K_n$, then $\textup{FS}(X,Y)$ is connected. Next, we assume that $\delta(Y)\leq n-2$.
			
			Since $2\delta(X)=3(n-\delta(Y)-1)+2$,  $n-\delta(Y)-1$ is even, and thus there exists an integer $k\geq1$ such that $2k=n-\delta(Y)-1$. Hence, we have \begin{align}
				\delta(X)=3k+1, \delta(Y)=n-2k-1, \label{s11}
			\end{align} which implies 
			$5k+2\leq n\leq 6k+1$
	since $\delta(Y)\geq \delta(X)>\frac{n}{2}$.

			If $k=1$, then $n=7$ and $\delta(X)=\delta(Y)=4$. Thus, by direct inspection, there exist two distinct vertices $x'_1,y'_1\in V(X)$ such that $x'_1$ and $y'_1$ are non-adjacent and have no common neighbors in $\overline{X}$. Hence, we have $x'_1y'_1\in E(X)$ and $|N_X[x'_1]\cup N_X[y'_1]|=|V(X)|=7$. Since $\delta_2(Y)\geq 2\delta(Y)$, it follows  that $\Delta_2(X)+\delta_2(Y)\geq \Delta_2(X)+2\delta(X)=15=2n+1$. By Theorem \ref{t3}, $\textup{FS}(X,Y)$ is connected. 
			
			Next, we assume that $k\geq2$.
			
			Let $\sigma\in V(\textup{FS}(X,Y))$, and $u,v\in V(Y)$ be two distinct vertices such that $u'v'\in E(X)$, where $u'=\sigma^{-1}(u)$ and $v'=\sigma^{-1}(v)$. By Lemma \ref{l1}, it suffices to prove  that  $u$ and $v$ are $(X,Y)$-exchangeable from $\sigma$. We now proceed by contradiction, assuming that $u$ and $v$ are not $(X,Y)$-exchangeable from $\sigma$, i.e., $\sigma\not\sim (u,v)\circ \sigma$. Thus, we have $uv\notin E(Y)$.
			
			Let $S_u=\sigma(N_X(u'))$, $S_v=\sigma(N_X(v'))$,  $B=N_Y(u)\cap N_Y(v)$, $W=B\setminus (S_u\cup S_v)$, $Q=S_u\cup \{u\}=\sigma(N_X[u'])$.  Then we have the following claims.
			\begin{claimnum}\label{cla3}
				$	S_u\cap S_v\cap B=\emptyset$.
			\end{claimnum}
			\begin{proof}
				Assume to the contrary that there exists vertex $v_1\in S_u\cap S_v\cap B$. Clearly, we have $X[\{u',v',\sigma^{-1}(v_1)\}]\cong K_3$ and $Y[\{u,v,v_1\}]\cong P_3$, which implies that $\sigma\sim (u,v)\circ \sigma$ by Lemma \ref{g} and Proposition \ref{p4}, a contradiction. 
			\end{proof}

				\begin{claimnum}\label{claim4}
				$|B\cap S_u|\leq1$ and  $|B\cap S_v|\leq1$. Furthermore, if $c\in B\cap Q$, then $Y[Q]$ is connected, and $u$ and $v$ belong to distinct connected components of $Y[Q]-\{c\}$.
			\end{claimnum} 
			
			\begin{proof}
				Since $Q=\sigma(N_X[u'])$, $k\geq2$ and \eqref{s11}, we have $|Q|\geq \delta(X)+1=3k+2\geq8$, and thus $2|Q|+3\delta(Y)\geq 3n+1$, which implies that Lemma \ref{wl5} holds. Now we consider the following three cases based on Lemma \ref{wl5}.
				
				If $Y[Q]$ is disconnected, then $u$ and $v$ belong to distinct connected components of $Y[Q]$. Otherwise,  both $u$ and $v$ belong to the same connected component $H_1$ of $Y[Q]$, and thus  $X[\sigma^{-1}(V(H_1))]$ contains $S_{|V(H_1)|}$ as a subgraph, and $H_1$ is Wilsonian by (i) of Lemma \ref{wl5}, which implies $\sigma\sim (u,v)\circ \sigma$ by Theorem \ref{th1}, Lemma \ref{l4} and Proposition \ref{p4}, a contradiction. Hence, we have $B\cap Q=\emptyset$, i.e., $|B\cap S_u|=0$.
				
				If $Y[Q]$ is $2$-connected, then $Y[Q]$ is almost-Wilsonian by (ii) of Lemma \ref{wl5}. On the other hand, since $d_X(u')\geq \delta(X)>\frac{n}{2}$, $X[N_X[u']]$ contains $S^+_{|Q|}$ as a subgraph. Hence, $\sigma\sim (u,v)\circ \sigma$ by Lemma \ref{l2}, Lemma \ref{l4} and Proposition \ref{p4}, a contradiction.
				
			Next, we consider the last case where	 $Y[Q]$ is connected and has a cut vertex $z$. Then $Y[Q]-\{z\}$  has exactly two connected components $H_3$ and $H_4$ by (iii) of Lemma \ref{wl5}. 
				
				If $z\notin \{u,v\}$, then  $u$ and $v$ belong to distinct connected components of $Y[Q]-\{z\}$. Otherwise, there exists some $i\in\{3,4\}$ such that $u,v\in V(H_i)$. If $H_i$ is bipartite, then $Y[V(H_i)\cup\{z\}]$ is Wilsonian by (iii) of Lemma \ref{wl5}, which implies that $\sigma\sim (u,v)\circ \sigma$ by Theorem \ref{th1}, Lemma \ref{l4} and Proposition \ref{p4}, a contradiction. If $H_i$ is non-bipartite, then  $\textup{FS}(S_{|V(H_i)|}, H_i)$ is connected by (iii) of Lemma \ref{wl5}, which implies that $\sigma\sim (u,v)\circ \sigma$ by  Lemma \ref{l4} and Proposition \ref{p4}, a contradiction. Hence, we have $N_{Y[Q]}(u)\cap N_{Y[Q]}(v)\subseteq\{z\}$, which implies $|B\cap S_u|\leq1$. Furthermore, if $c\in B\cap Q$, then $c=z$, and thus $u$ and $v$ belong to distinct connected components of $Y[Q]-\{c\}$.
				
				If $z=u$,  we now show that $H_i$ is non-bipartite and that $u$ is adjacent to at most a vertex of $H_i$,  where  $v\in V(H_i)$ and  $i\in \{3,4\}$. Otherwise, $H_i$ is bipartite, or $H_i$ is non-bipartite and $u$ is adjacent to at least two vertices of $H_i$, then $F[V(H_i)\cup \{z\}]$ is Wilsonian by (iii) of Lemma \ref{wl5}, which implies that $\sigma\sim (u,v)\circ \sigma$ by Theorem \ref{th1}, Lemma \ref{l4} and Proposition \ref{p4}, a contradiction.
				 It follows that $|B\cap S_u|\leq1$. Clearly, if $c\in B\cap Q$, then $u$ and $v$ belong to distinct connected components of $Y[Q]-\{c\}$.
				 
				 Similarly, if $z=v$, we obtain the same conclusion as in the case $z=u$.
				
				Combining the above arguments, we conclude that $|B\cap S_u|\leq1$, and that if $c\in B\cap Q$, then  $Y[Q]$ is connected and $u$ and $v$ belong to distinct connected components of $Y[Q]-\{c\}$.
				
				Let $Q'=S_v\cup \{v\}$. Then by a similar argument, we have $|B\cap S_v|\leq1$.
			\end{proof}
			
		
				\begin{claimnum}\label{claim5}
				 There exist $x\in S_u\cap S_v$ and $w\in W$ such that $xw\in E(Y)$.
			\end{claimnum} 
			
			\begin{proof}
				Firstly, we show $|S_u\cap S_v|\geq2k$. Since $uv\notin E(Y)$ and \eqref{s11}, we obtain $|B|\geq 2\delta(Y)-(n-2)=n-4k$. Combining this, \eqref{s11}, Claim \ref{cla3} and Claim \ref{claim4}, we have \begin{align}
					|S_u\cap S_v|&=|(S_u\setminus B)\cap (S_v\setminus B)|\nonumber \\ &\geq (|S_u|-1)+(|S_v|-1)-(n-|B|)\nonumber \\&\geq 2(\delta(X)-1)-n+|B|\nonumber\\ &\geq2k.\label{s13}
				\end{align}
				
				Secondly, we show $W\neq \emptyset$. Since Claim \ref{claim4}, $n\geq 5k+2$ and $|B|\geq n-4k$, we have $|W|\geq |B|-2\geq n-4k-2\geq k\geq2$, which implies $W\neq \emptyset$.
				
			Finally, we show that there exist $x\in S_u\cap S_v$ and $w\in W$ such that $xw\in E(Y)$.	Assume to the contrary that there are no edges between $S_u\cap S_v$ and $W$. Then $n-2k-1=\delta(Y)\leq d_Y(w)\leq n-1-|S_u\cap S_v|$ for each $w\in W$, and thus $|S_u\cap S_v|\leq 2k$. Combining this with \eqref{s13}, we have $|S_u\cap S_v|=2k$, $|S_u|=|S_v|=\delta(X)=3k+1$, $|B|=n-4k$, and $ |B\cap S_u|=|B\cap S_v|=1$. Specially, $B\cap S_u\neq B\cap S_v$ by Claim \ref{cla3}. Hence, $|W|=|B|-2=n-4k-2$.
				
				Since $ |B\cap S_u|=1$ and $u\notin B$, we have $ |B\cap Q|=1$. Without loss of generality, let $B\cap Q=\{c\}$. Then $c$ is a cut vertex of $Y[Q]$ by Claim \ref{claim4}. By (iii) of Lemma \ref{wl5}, each connected component of $Y[Q]-\{c\}$ has at most $n-\delta(Y)-1=2k$ vertices.
				Let $x\in S_u\cap S_v$. Then $x\neq c$ by Claim \ref{cla3}, and thus $x$ is adjacent to at most $2k$ vertices in $Q$. On the other hand, since $W\cap Q=\emptyset$ and $N_Y(x)\cap W=\emptyset$, we know that $x$ is adjacent to at most $n-|Q|-|W|=k$ vertices in $V(Y)\setminus Q$. Therefore, we have $d_Y(x)\leq 2k+k<\delta(X)\leq \delta(Y)$, a contradiction.
			\end{proof}
			
			\begin{claimnum}\label{cla1}
				Let  $x\in S_u\cap S_v$ and $w\in W$ satisfy Claim  \ref{claim5}, and let $x'=\sigma^{-1}(x)$ and $w'=\sigma^{-1}(w)$. Then $x'w'\notin  E(X)$.
			\end{claimnum}
			\begin{proof}
				Assume to the contrary that	$x'w'\in  E(X)$. Since $x\in S_u\cap S_v$, we have  $x'u',x'v'\in E(X)$, and thus $\{x'u',x'v',x'w',u'v'\}\subseteq E(X)$. Hence, the sequence of $(X,Y)$-friendly swaps
				$wx,wu,wv,wu,wx$ exchanges $u$ and $v$ from $\sigma$, which contradicts $\sigma\not\sim (u,v)\circ \sigma$. 
			\end{proof}

		\begin{claimnum}\label{cla2}
			Let $N_1=N_X(x')\cap N_X(w')$ and $N_2=N_X[w']\cap \sigma^{-1}(N_Y[w])$. Then $|N_1|\geq3$ and $|N_2|\geq k+2$.
		\end{claimnum}
		\begin{proof}
			By Claim \ref{cla1}, we have  $x'w'\notin E(X)$. Combining this, $n\leq 6k+1$ and \eqref{s11}, we obtain that \begin{align*}
				|N_1|= d_X(x')+d_X(w')- |N_X(x')\cup N_X(w')|\geq 2\delta(X)-n+2\geq3
			\end{align*} and 
			$	|N_2|\geq (\delta(X)+1)+(\delta(Y)+1)-|N_X[w']\cup \sigma^{-1}(N_Y[w])|\geq \delta(X)+\delta(Y)+2-n=k+2$. 
		\end{proof}
	
		 
		 \begin{claimnum}\label{claim6}
		 	 $N_1\cap N_2= N_2\cap N_X[x']=\emptyset$.
		 \end{claimnum}

		 	\begin{proof}
		 	Clearly, we have $N_1\cap N_2\subseteq N_2\cap N_X[x']$. It  suffices to prove that $N_2\cap N_X[x']=\emptyset$.	Assume to the contrary that there exists $h'\in N_2\cap N_X[x']$. 	By Claim \ref{cla1}, we have  $x'w'\notin E(X)$. Combining this and $u',v',x'\notin N_2$, 
		 		 we obtain $h'\notin\{u',v', x',w'\}$. Clearly, the sequence of $(X,Y)$-friendly swaps $$w\sigma(h'),wx,wu,wv,wu,wx,w\sigma(h')$$ exchanges $u$ and $v$ from $\sigma$, a contradiction. 
		 	\end{proof}
		 	
		 \begin{claimnum}\label{claim7}
		  $|N_Y(y)\cap \sigma(N_2)|\leq1$ for each $y\in \sigma(N_1)$.
		 \end{claimnum}  
			
			\begin{proof}
				Assume to the contrary that there exist  $y\in \sigma(N_1)$ and $h_1, h_2\in \sigma(N_2)$ such that $yh_1,yh_2\in E(Y)$. Let $y'=\sigma^{-1}(y)\in N_1$ and  $h'_i=\sigma^{-1}(h_i)\in N_2$ for each $i\in \{1,2\}$. Then $h'_i\neq w'$. Otherwise, $h_i=w$, and thus $yw\in E(Y)$, which implies $y'\in \sigma^{-1}(N_Y(w))$. Combining this and $\sigma^{-1}(y)\in N_1$, we have $y'\in N_1\cap N_2\subseteq N_2\cap N_X[x']$, which contradicts Claim \ref{claim6}. Furthermore, since $y'\in N_1$, $h'_i\in N_2$, $h'_iw'\in E(X)$ and $u'w',v'w',x'w'\notin E(X)$, we have   $h'_i\not\in \{u',v',x',y',w'\}$. 
				
				Since $\{u'v',u'x',v'x',x'y',y'w',w'h'_1,w'h'_2\}\subseteq E(X)$ and $\{wu,wv,wx,wh_1,wh_2, yh_1,yh_2\}\subseteq E(Y)$, the sequence of $(X,Y)$-friendly swaps $$wh_1,yh_1,yh_2,wh_2,wh_1,wx,wu,wv,wu,wx,wh_1,wh_2,yh_2,yh_1,wh_1$$ exchanges $u$ and $v$ from $\sigma$, a contradiction.
			\end{proof}
			
			Let $Q_x=\sigma(N_X[x'])$. Then $|Q_x|\geq8$ and $2|Q_x|+3\delta(Y)\geq 2(1+\delta(X))+3\delta(Y)=3n+1$, which implies that Lemma \ref{wl5} holds. Based on Claims \ref{cla3}--\ref{claim7} and Lemma \ref{wl5}, we now complete the proof for $k\geq2$ by deriving a contradiction.
			
			If $Y[Q_x]$ is $2$-connected, then $Y[Q_x]$ is almost-Wilsonian by (ii) of Lemma \ref{wl5}. On the other hand, since $\delta(X)>\frac{n}{2}$, $X[N_X[x']]$ contains $S^+_{|Q_x|}$ as a subgraph. Thus, we have $\sigma\sim (u,v)\circ \sigma$ by Lemma \ref{l2},  Lemma \ref{l4} and Proposition \ref{p4}, a contradiction.
			
		 If $Y[Q_x]$ is connected and has a cut vertex $z$, then by Claim \ref{cla2}, we can choose $y \in \sigma(N_1)$ with $y \neq z$ and a connected component $H$ of $Y[Q_x]-\{z\}$ not containing $y$. By (iii) of Lemma \ref{wl5}, we have $$|V(H)|\geq |Q_x|-(n-\delta(Y)-1)-1\geq \delta(X)+\delta(Y)+1-n=k+1.$$ By Claim \ref{claim6} and Claim \ref{claim7}, we obtain $V(H)\cap \sigma (N_2)=\emptyset$ and $|N_Y(y)\cap \sigma (N_2)|\leq1$. Combining this, $N_Y(y)\cap V(H)=\emptyset$ and Claim \ref{cla2}, we conclude that $$n\geq |N_Y(y)\cup V(H)\cup \sigma(N_2)|\geq \delta(Y)+(k+1)+(k+2)-1=n+1,$$ a contradiction.
			
				If $Y[Q_x]$ is disconnected, then by Claim \ref{cla2}, we can  choose $y \in \sigma(N_1)$ and a connected component $H$ of $Y[Q_x]$ not containing $y$. By (i) of Lemma \ref{wl5}, we have $$|V(H)|\geq |Q_x|-(n-\delta(Y)-1)\geq \delta(X)+\delta(Y)+2-n=k+2.$$ Similarly, we have $n\geq n+2$, a contradiction.
				
				Combining the above arguments, we complete the proof.
		\end{proof}
		
			We now present the proof of Theorem \ref{t1}.
		
		\begin{proof}[\textbf{Proof of Theorem \ref{t1}}]
		By Lemma \ref{l3},  without loss of generality, we may assume that $\delta(X)\leq \delta(Y)$. Then $2\delta(X)+3\delta(Y)\geq 3n-1$. If $Y\cong K_n$, then $\textup{FS}(X,Y)$ is connected by Lemma \ref{g}.  Next, we assume that $Y\not\cong K_n$.
		
		If $3\leq n\leq4$, then $2\delta(X)+3\delta(Y)\leq 5(n-2)<3n-1$, a contradiction. 
		
		If $n=5$, then $\delta(X)=\delta(Y)=3>\frac{5}{2}$ since $2\delta(X)+3\delta(Y)\geq 3n-1$ and $Y\not\cong K_n$. Thus, we have $\Delta(\overline{X})=1$, which implies that it contains an isolated vertex. It follows that  $X$ contains $S_{|V(X)|}$ as a subgraph. By Lemma \ref{wl2} and Theorem \ref{th1}, $\textup{FS}(X,Y)$ is connected.
		
		 Next, we assume that $n\geq6$.
		
		If $\delta(X)\leq \frac{n}{2}$, then $\Delta_2(X)\geq \lceil \frac{4\delta(X)+4}{3} \rceil$ by Lemma \ref{wl4}, and thus we have 
			$$\Delta_2(X)+\delta_2(Y)\geq\left\lceil \frac{4\delta(X)+4}{3} \right\rceil +2\delta(Y)\geq \left\lceil \frac{6n-6\delta(Y)+2}{3} \right\rceil +2\delta(Y)=2n+1.$$ By Theorem \ref{t3}, $\textup{FS}(X,Y)$ is connected.
		
		If  $\delta(X)> \frac{n}{2}$, then  $\delta(Y)> \frac{n}{2}$. By Theorem \ref{th3} and Theorem \ref{wt1}, $\textup{FS}(X,Y)$ is connected.
		
			Combining the above arguments, we complete the proof.
		\end{proof}

		By Theorem \ref{t1}, we have the following corollary.
		
		\begin{corollary}\label{c3}
			Let $X,Y$ be graphs on $n\geq3$ vertices. If $\delta(X),\delta(Y)\geq \left\lceil \frac{3n-1}{5} \right\rceil$, then $\textup{FS}(X,Y)$ is connected.
		\end{corollary}
		
		Clearly, Corollary \ref{c3} improves the bound $\lceil \frac{3n}{5} \rceil$ of Bangachev \cite{B}. By Lemma \ref{lem32}, we know that $\textup{FS}(C_4,C_4)$ and $\textup{FS}(K_{4,3},K_{4,3})$ are disconnected. Hence,  our result $\lceil \frac{3n-1}{5} \rceil$ is  optimal for $n=4$ and $n=7$.
		
		\section{The proof of Theorem \ref{t2}}
		
			\begin{lemma}\label{wl6}
			Let $Y$ be a graph on $n$ vertices, and let $\alpha$ be a positive integer. Let
			$Q\subseteq V(Y)$ with $|Q|\geq5$, and let $F=Y[Q]$.   Suppose $d_1(Y)\geq \alpha-1$, $d_2(Y)\geq \alpha$, and $2|Q|+3\alpha\geq 3n+2$. Then  the following three statements hold:
			
			{\rm(i)} If $F$ is disconnected, then $F$ has exactly two connected components $H_1$ and $H_2$,   $4\leq|Q|+\alpha-n+1\leq |V(H_i)|\leq n-\alpha-1$, and $\delta(H_i)>\frac{|V(H_i)|}{2}$ for each $i\in\{1,2\}$.
			
			{\rm(ii)} If $F$ is $2$-connected, then $F$ is almost-Wilsonian.
			
				{\rm(iii)} If $F$ is connected and $z$ is a cut vertex of $F$, then $F-\{z\}$  has exactly two connected components $H_3$ and $H_4$, $|Q|+\alpha-n\leq |V(H_j)|\leq n-\alpha-1$, and for each $j\in\{3,4\}$, either  $H_j\cong K_3$ or $H_j$ is Wilsonian. Furthermore, if $z$ is adjacent to at least two vertices of $H_j$ for some $j\in\{3,4\}$, then $F[V(H_j)\cup\{z\}]$ is Wilsonian.
		\end{lemma}
		\begin{proof}
			Let $v\in V(Y)$ with $d_Y(v)=d_1(Y)$. Then, for each $u\in Q$,  \begin{equation}
				d_F(u)\geq d_Y(u)-(n-|Q|) \geq 
				\begin{cases}
					|Q|+\alpha-n, & \text{if } u \neq v; \\
					|Q|+\alpha-n-1, & \text{if } u = v.
				\end{cases}
				\label{s17} 
			\end{equation}Since $2|Q|+3\alpha\geq 3n+2$, we have \begin{align}
			|Q|+\alpha-n\geq \max\{\frac{|Q|+2}{3},\frac{n-\alpha}{2}+1\},\label{s16}
			\end{align}
			 and thus $|Q|+\alpha-n\geq 3$ since $|Q|\geq5$ and $|Q|+\alpha-n$ is an integer.
			 
			  Next, we prove (i), (ii), and (iii) by considering the following three cases, respectively.
			
				\textbf{Case 1.} $F$ is disconnected.
		
		Since \eqref{s17} holds and $|Q|+\alpha-n\geq 3$, we have $\delta(F)\geq 2$, and thus there exists $u\in V(H)$ such that $u\neq v$ for each connected component $H$ of $F$.  Hence,  by \eqref{s17}, each connected component of $F$ has at least $|Q|+\alpha-n+1$ vertices. By \eqref{s16}, we have $3(|Q|+\alpha-n+1)\geq |Q|+5$, which implies that $F$ has exactly two connected components $H_1$ and $H_2$. Since $d_2(Y)\geq \alpha$,  for each $u\in Q\setminus\{v\}$, $u$ is non-adjacent to at most $n-\alpha-1$ vertices. Hence, we have $4\leq|Q|+\alpha-n+1\leq |V(H_i)|\leq n-\alpha-1$ for each  $i\in\{1,2\}$. Combining this, \eqref{s17} and \eqref{s16}, we have  $\delta(H_i)\geq |Q|+\alpha-n-1\geq \frac{n-\alpha}{2}>\frac{ |V(H_i)|}{2}$.
			
			\textbf{Case 2.} $F$ is $2$-connected.
			
		Since $|Q|+\alpha-n\geq 3$ and \eqref{s17} holds,	 at least $|Q|-1$ vertices in $F$ have degree at least $3$, which implies that $F$ is almost-Wilsonian.
			
				\textbf{Case 3.} $F$ is connected and $z$ is a cut vertex of $F$. 
				
				Similar to Case 3 of Lemma \ref{wl5}, $F-\{z\}$ has exactly two connected components $H_3$ and $H_4$, and $|Q|+\alpha-n\leq |V(H_j)|\leq n-\alpha-1$ for each $j\in\{3,4\}$. 
				By \eqref{s17}, for each $u\in V(H_j)$, we have  $d_{H_j}(u) \geq |Q|+\alpha-n-1$ if $u \neq v$, and $d_{H_j}(u) \geq |Q|+\alpha-n-2$ if $u = v$. 
				
				If $|Q|+\alpha-n=3$, then $3\leq |V(H_j)|\leq n-\alpha-1\leq 2(|Q|+\alpha-n)-3=3$ by \eqref{s16}, and thus $|V(H_j)|=3$ and $d_{H_j}(u) \geq2$ for each $u\in V(H_j)\setminus \{v\}$, which implies $H_j\cong K_3$. 
				
				If $|Q|+\alpha-n\geq 4$, then $\delta(H_j)\geq2$. We claim that $H_j$ is $2$-connected. Otherwise, $H_j$ has a cut vertex $w$. Since $\delta(H_j)\geq 2$, each connected component of $H_j-\{w\}$ contains at least two vertices. It follows that $H_j-\{w\}$ has at least two connected components,  and each connected component has at least $|Q|+\alpha-n-1$ vertices. By \eqref{s16}, this implies that $|V(H_j)|-1 \geq 2(|Q|+\alpha-n-1) \geq n-\alpha$, which contradicts $|V(H_j)| \leq n-\alpha-1$. Clearly, since $ |V(H_j)|\leq n-\alpha-1$ and \eqref{s16} holds, we have $d_{H_j}(u) \geq |Q|+\alpha-n-1>\frac{|V(H_j)|}{2}$ if $u \neq v$,  which implies $H_j\notin\{C_{|V(H_j)},\theta_0\}$. On the other hand, If $H_j$ is a bipartite graph with bipartition $(A, B)$ and $|B|\geq|A|$, then $|B|\geq2$ and there exists $u\in B\setminus\{v\}$ such that $|Q|+\alpha-n-1\leq d_{H_j}(u)\leq |A|\leq \frac{|V(H_j)|}{2}$, a contradiction. Therefore, $H_j$ is Wilsonian.
				
				Clearly, if $z$ is adjacent to at least two vertices of $H_j$ for some $j\in\{3,4\}$, then $F[V(H_j)\cup\{z\}]$ is Wilsonian.
				
				Combining the above arguments, we complete the proof.
		\end{proof}
		
		\begin{lemma}\label{ll1}
				Let $X,Y$ be graphs on $n$ vertices with $\delta(X)>\frac{n}{2}$, and let $\sigma\in V(\textup{FS}(X,Y))$. Let
				$u,v$ be two distinct vertices of $Y$ with $u'v'\in E(X)$ and $\sigma\not\sim (u,v)\circ \sigma$, where $u'=\sigma^{-1}(u)$ and $v'=\sigma^{-1}(v)$. Let $S_u=\sigma(N_X(u'))$, $S_v=\sigma(N_X(v'))$, $Q_u=S_u\cup \{u\}$, $Q_v=S_v\cup \{v\}$, $F=Y[Q_u]$,  and $B=N_Y(u)\cap N_Y(v)$. If $(Q_u, Y)$  satisfies the conditions of Lemma \ref{wl6}, then $|B\cap S_u|\leq1$, and furthermore, if $c\in B\cap Q_u$, then $F$ is connected, and  $u$ and $v$ belong to distinct connected components of $F-\{c\}$.  If $(Q_v, Y)$  satisfies the conditions of Lemma \ref{wl6}, then $|B\cap S_v|\leq1$.
		\end{lemma}
		\begin{proof}
	Clearly, $uv\notin E(Y)$ since $u'v'\in E(X)$ and $\sigma\not\sim (u,v)\circ \sigma$. Now	we consider the following three cases based on Lemma \ref{wl6}.
		
			Similarly to the proof of Claim \ref{claim4}, if $F$ is disconnected, then $|B\cap S_u|=|B\cap Q_u|=0$; if $F$ is $2$-connected, we obtain a contradiction.
			
			If $F$ is connected and $z$ is a cut vertex of $F$, then 	by (iii) of Lemma \ref{wl6}, $F-\{z\}$ has exactly two connected components $H_3$ and $H_4$, and $H_j\cong K_3$ or $H_j$ is Wilsonian for each $j\in\{3,4\}$. 
			
			If $z\notin \{u,v\}$, then we claim that $u$ and $v$ belong to distinct connected components of $F-\{z\}$. Otherwise, there exists some $i\in \{3,4\}$ such that $u,v\in V(H_i)$. Clearly, $H_i\not\cong K_3$ since $uv\notin E(Y)$, and thus  $H_i$ is Wilsonian. By  Theorem \ref{th1} and Lemma \ref{l4},  $\textup{FS}(X[\sigma^{-1}(V(H_i))], H_i)$ is connected,  which implies that $\sigma\sim (u,v)\circ \sigma$ by Proposition \ref{p4}, a contradiction.
			Hence, we have $N_{F}(u)\cap N_F(v)\subseteq \{z\}$. It follows that $|B\cap S_u|\leq1$. 
			
				If $z=u$ with $v\in V(H_i)$ or  $z=v$ with $u\in V(H_i)$, we now show that $u$ is adjacent to at most a vertex of $H_i$. Otherwise, $F[V(H_i)\cup \{z\}]$ is Wilsonian by (iii) of Lemma \ref{wl6}, which implies that $\sigma\sim (u,v)\circ \sigma$ by Theorem \ref{th1},   Lemma \ref{l4} and Proposition \ref{p4}, a contradiction. It follows that  $|B\cap S_u|\leq1$. 
				
			Combining the above arguments, if $c\in B\cap Q_u$, then  $F$ is connected, and   $u$ and $v$ belong to distinct connected components of $F-\{c\}$.

				Similarly, if $(Q_v, Y)$ satisfies the conditions of Lemma \ref{wl6}, then $|B\cap S_v|\leq1$.
			
			This completes the proof
		\end{proof}
		
		\begin{lemma}\label{ll2}
		Let  $X,Y, n, \sigma, u,v,u',v',S_u,S_v$, and $B$ 	be as defined in Lemma \ref{ll1} with $\delta(X)>\frac{n}{2}$. Let $W=B\setminus (S_u\cup S_v)$. If there exist vertices $x\in S_u\cap S_v$ and $w\in W$ with $xw\in E(Y)$, and if, setting $x'=\sigma^{-1}(x)$ and $Q_x=\sigma(N_X[x'])$, there exists an integer $\alpha$ such that $\delta(Y)\ge\alpha-1$ and $d_Y(w)\ge d_2(Y)\ge\alpha$, and $(Q_x,Y)$ satisfies the conditions of Lemma \ref{wl6}, then $3n\ge \delta(X)+d_X(x')+3\alpha+2$.
		\end{lemma}
		\begin{proof}
			Let $w'=\sigma^{-1}(w)$. Then $w'u',w'v'\notin E(X)$ and $x'v',x'u'\in E(X)$. Furthermore, we have $x'w'\notin E(X)$. Otherwise, the sequence of $(X,Y)$-friendly swaps
			$wx,wu,wv,wu,wx$ exchanges $u$ and $v$ from $\sigma$, which contradicts $\sigma\not\sim (u,v)\circ \sigma$.
			
			Let $N_1=N_X(x')\cap N_X(w')$ and $N_2=N_X[w']\cap \sigma^{-1}(N_Y[w])$. Then, since $x'w'\notin E(X)$ and  $d_Y(w)\geq \alpha$, we have \begin{align}
				|N_1|\geq  2\delta(X)-n+2\geq3\label{s19}
			\end{align} and \begin{align}
				|N_2|\geq \delta(X)+\alpha+2-n.\label{s20}
			\end{align}
			Similarly to  the proof of Claim \ref{claim6} and Claim \ref{claim7}, we have $$
	N_2\cap N_X[x']=\emptyset, \qquad |N_Y(y)\cap \sigma(N_2)|\leq 1 \text{ for each } y\in \sigma(N_1).$$Since $(Q_x,Y)$ satisfies the conditions of Lemma \ref{wl6}, we complete the proof by the following arguments based on  Lemma \ref{wl6}.

			If $Y[Q_x]$ is $2$-connected, then $Y[Q_x]$ is almost-Wilsonian by (ii) of Lemma \ref{wl6}. On the other hand, since $\delta(X)>\frac{n}{2}$, $X[N_X[x']]$ contains $S^+_{|Q_x|}$ as a subgraph. Thus, we have $\sigma\sim (u,v)\circ \sigma$ by Lemma \ref{l2}, a contradiction.
			
			If $Y[Q_x]$ is disconnected, choose $y \in \sigma(N_1)$ and a connected component $H$ of $Y[Q_x]$ not containing $y$. If $Y[Q_x]$ is connected and has a cut vertex $z$, then by \eqref{s19}, we can choose $y \in \sigma(N_1)$ with $y \neq z$ and $d_Y(y)\geq \alpha$, and a connected component $H$ of $Y[Q_x]-\{z\}$ not containing $y$. By Lemma \ref{wl6}, we have $$|V(H)|\geq |Q_x|+\alpha-n=d_X(x')+1+\alpha-n.$$ Since $
			N_2\cap N_X[x']=\emptyset$ and $|N_Y(y)\cap \sigma(N_2)|\leq 1$, 
			we obtain $V(H)\cap \sigma (N_2)=\emptyset$. Combining this, $N_Y(y)\cap V(H)=\emptyset$, \eqref{s20}, $|N_Y(y)\cap \sigma(N_2)|\leq 1$, and $d_Y(y)\geq \alpha$, we conclude that \begin{align*}
				n&\geq |N_Y(y)\cup V(H)\cup \sigma (N_2)|\\&\geq \alpha+(d_X(x')+1+\alpha-n)+(\delta(X)+\alpha+2-n)-1\\&=d_X(x')+\delta(X)+3\alpha+2-2n.
			\end{align*} 
			
			This completes the proof.
		\end{proof}
		
		\begin{lemma}\label{113}
			Let $X,Y$ be graphs on $n\geq3$ vertices with $\frac{n}{2}<\delta(X)\leq \delta(Y)$. If $d_2(X)>\delta(X)$ and $2\delta(X)+3\delta(Y)\geq 3n-2$, then $\textup{FS}(X,Y)$ is connected 
		\end{lemma}
		\begin{proof}
			Clearly, both $X$ and $Y$ are connected since $\frac{n}{2}<\delta(X)\leq \delta(Y)$.
			
			If $3\leq n\leq 8$, then $2\delta(X)+3\delta(Y)\geq 3n-1$ since $\frac{n}{2}<\delta(X)\leq \delta(Y)$, and thus $\textup{FS}(X,Y)$ is connected by Theorem \ref{t1}. If $2\delta(X)+3\delta(Y)\geq 3n-1$, then the result holds by Theorem \ref{t1}. Next, we assume that $n\geq9$ and $2\delta(X)+3\delta(Y)= 3n-2$.
			 Clearly, $\delta(Y)\leq n-2$.
			Without loss of generality,	let $z'\in V(X)$ with $d_X(z')=\delta (X)$.
			
			\begin{claimnum}\label{cla4}
			 For each $\tau\in  V(\textup{FS}(X,Y))$, we have 	$\tau\sim (\tau(u'),\tau(v'))\circ \tau$ for each $u'v'\in E(X-\{z'\})$. 
			\end{claimnum}
			\begin{proof}
				Assume to the contrary that there exist $\sigma\in  V(\textup{FS}(X,Y))$ and $u'v'\in E(X-\{z'\})$ such that  $\sigma\not\sim (u,v)\circ \sigma$, where $u=\sigma(u')$ and $v=\sigma(v')$. Then $uv\notin E(Y)$. Let $S_u$, $S_v$, $Q_u$, $Q_v$, $B$, and $W$ be as defined in Lemma \ref{ll1} and Lemma \ref{ll2}. 
				
				Firstly,  by a similar argument of the proof of Claim \ref{cla3}, we have  \begin{align}
					S_u\cap S_v\cap B=\emptyset.\label{s18}
				\end{align}
				
				Secondly, we show that $|W|>0$ and $|S_u\cap S_v|\geq2$. 
				Since $uv\notin E(Y)$, we have $|B|\geq 2\delta(Y)+2-n$, and thus $|W|=|B|-|B\cap (S_u\cup S_v)|\geq 2\delta(Y)-n>0$.
				
				Since  $d_2(X)>\delta(X)$, we have $d_X(v')\geq d_2(X)\geq\delta (X)+1\geq 6$ and $d_X(u')\geq \delta (X)+1\geq6$. Then, it follows that $2|Q_u|+3\delta(Y)\geq 2(\delta (X)+2)+3\delta(Y)=3n+2$ and $2|Q_v|+3\delta(Y)\geq 3n+2$, which implies that both $(Q_u, Y)$ and $(Q_v, Y)$ satisfy the conditions of Lemma \ref{wl6}. By Lemma \ref{ll1}, we have $|B\cap S_u|\leq 1$ and  $|B\cap S_v|\leq 1$.
				  Combining this, \eqref{s18}, and  $|B|\geq 2\delta(Y)+2-n$, we conclude that \begin{align}
					|S_u\cap S_v|&=|(S_u\setminus B)\cap (S_v\setminus B)|\nonumber \\ &\geq (|S_u|-1)+(|S_v|-1)-(n-|B|)\nonumber\\
					&\geq d_X(u')+d_X(v')-(n-|B|+2)\nonumber\\ &\geq2(\delta(X)+1)+2\delta(Y)-2n\nonumber\\ &\geq n-\delta(Y)\geq2.\label{s21}
				\end{align}
				
				Thirdly, we show that there exist $x\in (S_u\cap S_v)\setminus \{\sigma(z')\}$ and $w\in W$ satisfy $xw\in E(Y)$. 	Assume to the contrary that $xw\not\in E(Y)$ for each $x\in (S_u\cap S_v)\setminus \{\sigma(z')\}$ and $w\in W$. Since \eqref{s21} and $w\notin N_Y(w)\cup (S_u\cap S_v)$ for each $w\in W$, we have $|N_Y(w)\cap S_u\cap S_v|\geq \delta(Y)+|S_u\cap S_v|-(n-1)\geq1$, and thus  $\sigma(z')\in S_u\cap S_v$ such that $w\sigma(z')\in E(Y)$, which implies that $\delta(Y)\leq d_Y(w)\leq n-|S_u\cap S_v|$.  Combining this with \eqref{s21}, we know that equality holds everywhere in \eqref{s21}, that is, $|S_u\cap S_v|=n-\delta(Y)\geq2, |S_u|=|S_v|=\delta(X)+1, |B|=2\delta(Y)+2-n$, and $ |B\cap S_u|=|B\cap S_v|=1.$ Moreover, by \eqref{s18}, we have  $|W|=|B|-2=2\delta(Y)-n$.
				
				Clearly, $|Q_u|=|S_u|+1=\delta(X)+2$.	Without loss of generality, let $B\cap Q_u=\{c\}$. Then, by Lemma \ref{ll1}, $c$ is a cut vertex. By Lemma \ref{wl6}, each connected component of $Y[Q_u\setminus\{c\}]$ has at most $n-\delta(Y)-1$ vertices. Since $|S_u\cap S_v|\geq2$, there exists a vertex $x\in (S_u\cap S_v)\setminus \{\sigma(z')\}$. Since $c\in B$ and  \eqref{s18}, we have $x\neq c$, and thus $|N_Y(x)\cap Q_u|\leq n-\delta(Y)-1$.  Combining this, $|N_Y(x)\cap W|=\emptyset$ and $W\cap Q_u=\emptyset$, we conclude that \begin{align*}
					d_Y(x)&\leq (n-\delta(Y)-1)+(n-|Q_u|-|W|)\\&=(n-\delta(Y)-1)+n-(\delta(X)+2)-(2\delta(Y)-n)\\&=3n-3\delta(Y)-\delta(X)-3=\delta(X)-1<\delta(Y),
				\end{align*}a contradiction.
				
				Finally, we complete the proof of Claim \ref{cla4}  by deriving a contradiction.
				Let $x'=\sigma^{-1}(x)$ and $Q_x=\sigma(N_X[x'])$. Then $d_X(x')\geq \delta(X)+1$, and  $(Q_x, Y)$ satisfies the conditions of Lemma \ref{wl6}. Therefore, by Lemma \ref{ll2}, we have $n\geq \delta(X)+d_X(x')+3\delta(Y)+2-2n\geq 2\delta(X)+3\delta(Y)+3-2n\geq n+1$, a contradiction.
			\end{proof}
			
			Now we show that  $\textup{FS}(X,Y)$ is connected.
			 Let $D_y=\{\tau\in V(\textup{FS}(X,Y)): \tau(z')=y\}$ for each $y\in V(Y)$. Then $\tau\sim (\tau(u'_1),\tau(v'_1))\circ \tau$ for each $\tau\in D_y$ and $u'_1,v'_1\in V(X)\setminus\{z'\}$ with $u'_1v'_1\in E(X)$ by Claim \ref{cla4}, and thus any two bijections in $D_y$ belong to the same connected component of $\textup{FS}(X,Y)$ since $X-\{z'\}$ is connected.
			Furthermore, we have  $V(\textup{FS}(X,Y))=\cup_{y\in V(Y)}D_y$. Since $X$ is connected, there exists $z'_1\in V(X)$ such that $z'z'_1\in E(X)$. For each edge $y_1y_2\in E(Y)$, there exists $\tau\in D_{y_1}$ such that $\tau(z')=y_1$ and $\tau(z'_1)=y_2$. Clearly, $\tau$ and  $(y_1,y_2)\circ\tau$ are adjacent in $\textup{FS}(X,Y)$, and $(y_1,y_2)\circ\tau\in D_{y_2}$, which implies that  $D_{y_1}$ and $D_{y_2}$ are in the same connected component of $\textup{FS}(X,Y)$. Combining this and $Y$ is connected, we conclude that $\textup{FS}(X,Y)$ is connected.
		\end{proof}

		\begin{lemma}\label{wl7}
			Let $X,Y$ be graphs on $n\geq3$ vertices with $\frac{n}{2}<\delta(X)\leq \delta(Y)$. If $d_2(Y)>\delta(Y)$ and $2\delta(X)+3\delta(Y)\geq 3n-3$, then $\textup{FS}(X,Y)$ is connected.
		\end{lemma}
		\begin{proof}
			
	Clearly, both $X$ and $Y$ are connected 	since $\frac{n}{2}<\delta(X)\leq \delta(Y)$.
			
	If $3\leq n\leq 8$, then $2\delta(X)+3\delta(Y)\geq 3n-1$ since $\frac{n}{2}<\delta(X)\leq \delta(Y)$, and thus $\textup{FS}(X,Y)$ is connected by Theorem \ref{t1}. Next, we assume that $n\geq9$. 	Without loss of generality,	let $y_0\in V(Y)$ with $d_Y(y_0)=\delta (Y)$.

	\begin{comment}
			We now prove (i) and (ii) sequentially.
		
		(i) If $2\delta(X)+3\delta(Y)\geq 3n-1$, then the result holds by Theorem \ref{t1}. Next, we assume that $2\delta(X)+3\delta(Y)= 3n-2$. Clearly, $\delta(Y)\leq n-2$.
		
		Without loss of generality,	let $z'\in V(X)$ with $d_X(z')=\delta (X)$.

		Now we show that $\sigma\sim (u,v)\circ \sigma$ for each $\sigma\in  V(\textup{FS}(X,Y))$ and $u'v'\in E(X-\{z'\})$, where $u=\sigma(u')$ and $v=\sigma(v')$. 
		Assume to the contrary that there exist $\sigma\in  V(\textup{FS}(X,Y))$ and $u'v'\in E(X-\{z'\})$ such that  $\sigma\not\sim (u,v)\circ \sigma$. Let $S_u$, $S_v$, $Q_u$, $Q_v$, $B$, and $W$ be as defined in Lemma \ref{ll1} and Lemma \ref{ll2}. 	Then,  by a 
			
			Since  $d_2(X)>\delta(X)$, we have $d_X(u')\geq d_2(X)\geq\delta (X)+1\geq 5$ and $d_X(u')\geq \delta (X)+1\geq5$, and thus $2|Q_u|+3\delta(Y)\geq 2(\delta (X)+2)+3\delta(Y)=3n+2$ and $2|Q_v|+3\delta(Y)\geq 3n+2$, which implies that both $(Q_u, Y)$ and $(Q_v, Y)$ satisfy Lemma \ref{wl6}. Since $uv\notin E(Y)$, we obtain that $|B|\geq 2\delta(Y)+2-n$. Combining this, \eqref{s18}, and Lemma \ref{ll1}, we 
			
			\begin{claimnum}\label{claim10}
				There exist $x\in (S_u\cap S_v)\setminus \{\sigma(z')\}$ and $w\in W$ satisfy $xw\in E(Y)$.
			\end{claimnum} 
			
			\begin{proof}
				Assume to the contrary that $xw\in E(Y)$ for each $x\in (S_u\cap S_v)\setminus \{\sigma(z')\}$ and $w\in W$. Since \eqref{s21} and $w\notin N_Y(w)\cup (S_u\cap S_v)$ for each $w\in W$, we have $|N_Y(w)\cap S_u\cap S_v|\geq \delta(Y)+|S_u\cap S_v|-(n-1)\geq1$, and thus  $\sigma(z')\in S_u\cap S_v$ and $w\sigma(z')\in E(Y)$ for each $w\in W$, which implies that $\delta(Y)\leq d_Y(w)\leq n-|S_u\cap S_v|$.  Combining this with \eqref{s21}, we know that equality holds everywhere in \eqref{s21}, that is, $|S_u\cap S_v|=n-\delta(Y)\geq2, |S_u|=|S_v|=\delta(X)+1, |B|=2\delta(Y)+2-n$, and $ |B\cap S_u|=|B\cap S_v|=1.$ Moreover, by \eqref{s18}, we have $(B\cap S_u)\cap (B\cap S_v)=\emptyset$. Hence, $|W|=|B|-2=2\delta(Y)-n$.
				
				Clearly, $|Q_u|=|S_u|+1=\delta(X)+2$.	Without loss of generality, let $B\cap Q_u=\{c\}$. Then, by Lemma \ref{ll1}, $c$ is a cut vertex. By Lemma \ref{wl6}, each connected component of $Y[Q_u\setminus\{c\}]$ has at most $n-\delta(Y)-1$ vertices. Since $|S_u\cap S_v|\geq2$, there exists a vertex $x\in (S_u\cap S_v)\setminus \{\sigma(z')\}$. Since $c\in B$ and  \eqref{s18}, we have $x\neq c$, and thus $|N_Y(x)\cap Q_u|\leq n-\delta(Y)-1$.  Combining this, $|N_Y(x)\cap W|=\emptyset$ and $W\cap Q_u=\emptyset$, we conclude that \begin{align*}
					d_Y(x)&\leq (n-\delta(Y)-1)+(n-|Q|-|W|)\\&=(n-\delta(Y)-1)+n-(\delta(X)+2)-(2\delta(Y)-n)\\&=3n-3\delta(Y)-\delta(X)-3=\delta(X)-1<\delta(Y),
				\end{align*}a contradiction.
				
				This completes the proof of Claim \ref{claim10}.
			\end{proof}
			
			By Claim \ref{claim10},  there exist $x\in (S_u\cap S_v)\setminus \{\sigma(z')\}$ and $w\in W$ satisfy $xw\in E(Y)$.  Let $x'=\sigma^{-1}(x)$ and $Q_x=\sigma(N_X[x'])$. Then $d_X(x')\geq \delta(X)+1$, and thus $(Q_x, Y)$ satisfy Lemma \ref{wl6}, By Lemma \ref{ll2}, we have $n\geq \delta(X)+d_X(x')+3\delta(Y)+2-2n\geq 2\delta(X)+3\delta(Y)+3-2n\geq n+1$, a contradiction.
			
			Therefore, $\sigma\sim (u,v)\circ \sigma$ for each $\sigma\in  V(\textup{FS}(X,Y))$ and $u'v'\in E(X-\{z'\})$.
			
			Let $D_y=\{\sigma\in V(\textup{FS}(X,Y)): \sigma(z')=y\}$ for each $y\in V(Y)$. Then $\sigma\sim (\sigma(u'_1),\sigma(v'_1))\circ \sigma$ for each $\sigma\in D_y$ and $u'_1,v'_1\in V(X)\setminus\{z'\}$ since $X-\{z'\}$ is connected, and thus any two bijections in $D_y$ belong to the same connected component of $\textup{FS}(X,Y)$.
			Furthermore, we have  $V(\textup{FS}(X,Y))=\cup_{y\in V(Y)}D_y$. Since $X$ is connected, there exists $z'_1\in V(X)$ such that $z'z'_1\in E(X)$. For each edge $y_1y_2\in E(Y)$, there exists $\sigma\in D_{y_1}$ such that $\sigma(z')=y_1$ and $\sigma(z'_1)=y_2$. Clearly, $(y_1,y_2)\circ\sigma\sigma\in E(\textup{FS}(X,Y))$ and $(y_1,y_2)\circ\sigma\in D_{y_2}$. Combining this and $Y$ is connected, we conclude that $\textup{FS}(X,Y)$ is connected.
	\end{comment}
			
		\begin{claimnum}\label{cla5}
			 For each $\tau\in  V(\textup{FS}(X,Y))$, we have 	$\tau\sim (\tau(u'),\tau(v'))\circ \tau$ for each $u'v'\in E(X-\{\tau^{-1}(y_0)\})$. 
		\end{claimnum}
			 \begin{proof}
			 	
			 	Assume to the contrary that there exist $u'v'\in  E(X-\{\sigma^{-1}(y_0)\})$ and $\sigma \in V(\textup{FS}(X,Y))$  such that $\sigma\not\sim (u,v)\circ \sigma$, where $u=\sigma(u')$ and $v=\sigma(v')$. Then $uv\notin E(Y)$.  Let $S_u$, $S_v$, $Q_u$, $Q_v$, $B$, and $W$ be as defined in Lemma \ref{ll1} and Lemma \ref{ll2}. 
			 	
			 	Since $\delta(X)>\frac{n}{2}$, $n\geq 9$ and $u,v\in V(X-\{y_0\})$, we have $|Q_u|\geq 6$, $|Q_v|\geq 6$, $2|Q_u|+3(\delta(Y)+1)\geq 2(\delta(X)+1)+3(\delta(Y)+1)\geq 3n+2$ and $2|Q_v|+3(\delta(Y)+1)\geq 3n+2$, which implies that both $(Q_u, Y)$ and $(Q_v, Y)$ satisfy the conditions of Lemma \ref{wl6}. By Lemma \ref{ll1}, $|B\cap S_u|\leq1$ and $|B\cap S_v|\leq1$. Since $u,v\in V(Y-\{y_0\})$, we have $|B|\geq d_Y(u)+d_Y(v) -|N_Y(u)\cup N_Y(v)|\geq 2\delta(Y)+4-n$, and thus  \begin{align}
			 		|S_u\cap S_v|&=|(S_u\setminus B)\cap (S_v\setminus B)|\nonumber \\ &\geq (|S_u|-1)+(|S_v|-1)-(n-|B|)\nonumber \\&\geq 2\delta(X)+2\delta(Y)+2-2n\nonumber\\&\geq n-\delta(Y)-1\label{s22}
			 	\end{align} and $|W|\geq |B|-2\geq 2\delta(Y)+2-n\geq3$. 
			 	
			 	Since $|W|\geq 3$, there exists  $w\in W\setminus\{y_0\}$. Then $d_Y(w)\geq \delta(Y)+1$ and $w\notin S_u\cap S_v$. Combining this and \eqref{s22}, we have  $|N_Y(w)\cap S_u\cap S_v|\geq (\delta(Y)+1)+(n-\delta(Y)-1)-(n-1)=1$. Let $x\in N_Y(w)\cap S_u\cap S_v$ and $Q_x=\sigma(N_X[x'])$ with $\sigma(x')=x$. Then $xw\in E(Y)$ and $|Q_x|\geq \delta(X)+1\geq6$ and $2|Q_x|+3(\delta(Y)+1)\geq 3n+2$,  which implies that  $(Q_x, Y)$ satisfy the conditions of Lemma \ref{wl6}. By Lemma \ref{ll2}, we have $n\geq 2\delta(X)+3(\delta(Y)+1)+2-2n=n+2$, a contradiction.
			 \end{proof}

			 
			 Let $D_{y'}=\{\tau\in V(\textup{FS}(X,Y)): \tau(y')=y_0\}$ for each $y'\in V(X)$. Then $\tau\sim (\tau(y'_1),\tau(y'_2))\circ \tau$ for each $\tau\in D_{y'}$ and $y'_1y'_2\in E(X- \{y'\})$ by Claim \ref{cla5}, and thus any two bijections in $D_{y'}$ belong to the same connected component of $\textup{FS}(X,Y)$  since $X-\{y'\}$ is connected. Furthermore, we have  $V(\textup{FS}(X,Y))=\cup_{y'\in V(X)}D_{y'}$. For each edge $y'_3 y'_4\in E(X)$, there exists $\phi\in D_{y'_3}$ such that $\phi(y'_4)\phi(y'_3)\in E(Y)$. Clearly, $\phi$ and  $(\phi(y'_3),\phi(y'_4))\circ \phi$  are adjacent in $\textup{FS}(X,Y)$, and $(\phi(y'_3),\phi(y'_4))\circ \phi\in D_{y'_4}$ . Combining this and $X$ is connected, we conclude that $\textup{FS}(X,Y)$ is connected.
			 
			 This complete the proof.
		\end{proof}
		
		We now present the proof of Theorem \ref{t2}. For convenience, we set $g(X,Y)\coloneqq 2\min\{d_1(X)+d_2(X), d_1(Y)+d_2(Y)\} + 3\max\{d_1(X)+d_2(X), d_1(Y)+d_2(Y)\}$.
		
			\begin{proof}[\textbf{Proof of Theorem \ref{t2}}]
				We prove by induction on $n$. The base case $n=3$  follows directly.
			
			Suppose $n\geq4$ and the statement holds for $n-1$.
			
			For convenience, set $s=d_1(X)+d_2(X)$ and $t=d_1(Y)+d_2(Y)$. By Lemma \ref{l3}, we have $\textup{FS}(X,Y)\cong \textup{FS}(Y,X)$. Thus, without loss of generality, we may assume that $s\leq t$, which implies that \begin{align}
				g(X,Y)=2s+3t\geq 6n-3.\label{s23}
			\end{align}We complete the proof by the following three cases.


			 \textbf{Case 1.} $d_1(X)\leq \frac{n}{2}$.
			  
			  Since $\delta_2(Y)\geq t$, $2s+3t\geq 6n-3$ and Lemma \ref{wl4}, we have $3(\Delta_2(X)+\delta_2(Y))\geq 2(s+2)+3t\geq 6n+1$, which implies that  $\Delta_2(X)+\delta_2(Y)\geq 2n+1$. By Theorem \ref{t3}, $\textup{FS}(X,Y)$ is connected.

			  \textbf{Case 2.} $d_1(X)> \frac{n}{2}$ and $d_1(Y)\leq \frac{n}{2}$.
			  
			 Since $s\leq t$, we have $d_2(Y)>\frac{n}{2}$ and 
			  $d_2(Y)-d_1(Y)=t-2d_1(Y)\geq s-2d_1(Y)\geq 2d_1(X)-2d_1(Y)\geq2$. Let $y_0\in V(Y)$ with $d_Y(y_0) =d_1(Y)$. Then  $d_1(Y-\{y_0\})\geq d_2(Y)-1$ and $Y-\{y_0\}$ is connected, which implies that $d_1(Y-\{y_0\})+d_2(Y-\{y_0\})\geq 2(d_2(Y)-1)\geq t$.
			  
			Since $d_1(X)> \frac{n}{2}$, $X-\{x'\}$ is connected  for each $x'\in V(X)$. Furthermore, we have  $d_1(X-\{x'\})+d_2(X-\{x'\})\geq s-2$.
			
			Thus, we obtain $g(X-\{x'\},Y-\{y_0\})\geq 2(s-2)+3t\geq 6(n-1)-1$. By the induction hypothesis, $\textup{FS}(X-\{x'\},Y-\{y_0\})$ is connected for each $x'\in V(X)$. Therefore,  $\textup{FS}(X,Y)$ is connected by Corollary \ref{c4}.
			
			\textbf{Case 3.} $d_1(X)> \frac{n}{2}$ and $d_1(Y)> \frac{n}{2}$.
			
			\textbf{Subcase 3.1.}  $d_2(X)-d_1(X)\geq2$.
			
			Since $d_2(X)-d_1(X)\geq2$,    there exists a unique vertex $x'_0\in V(X)$ satisfying $d_X(x'_0)= d_1(X)$. Thus,  we have $d_1(X-\{x'_0\})+d_2(X-\{x'_0\})\geq 2(d_2(X)-1)\geq s$ and $d_1(Y-\{y\})+d_2(Y-\{y\})\geq  t-2$ for each $y\in V(Y)$, which implies that $g(X-\{x'_0\},Y-\{y\})\geq g(X,Y)-6\geq 6(n-1)-3$.
			 Furthermore, since $d_1(X),d_1(Y)> \frac{n}{2}$, both $X-\{x'_0\}$ and  $Y-\{y\}$ are connected. By the induction hypothesis, $\textup{FS}(X-\{x'_0\},Y-\{y\})$ is connected for each $y\in V(Y)$. By Corollary \ref{c4},  $\textup{FS}(X,Y)$ is connected.
			 
			 \textbf{Subcase 3.2.} $d_2(Y)-d_1(Y) \geq 2$.
			 
			 By a similar argument of Subcase 3.1, $\textup{FS}(X,Y)$ is connected.

			  \textbf{Subcase 3.3.} $d_2(X)-d_1(X)=d_2(Y)-d_1(Y)=0$.
			 
			 Since  $s\leq t$, we have $\delta(X)\leq \delta(Y)$, and thus $2\min(\delta(X),\delta(Y))+3\max(\delta(X),\delta(Y))=\frac{2s+3t}{2}\geq3n-1$ by \eqref{s23}. By Theorem \ref{t1}, $\textup{FS}(X,Y)$ is connected.
			 
			 \textbf{Subcase 3.4.} $d_2(X)-d_1(X)=d_2(Y)-d_1(Y)=1$.
			 
			There exist unique vertices $x'_0 \in V(X)$ and $y_0 \in V(Y)$ such that $d_X(x'_0)=d_1(X)\leq n-2$ and $d_Y(y_0)=d_1(Y)\leq n-2$, respectively. Let $A=V(X)\setminus N_X(x'_0)$, $B=V(Y)\setminus N_Y(y_0)$, $D_{x'}=\{\sigma\in V(\textup{FS}(X,Y)) : \sigma(x')=y_0\}$ for each $x'\in A$, and $D_{y}=\{\sigma\in V(\textup{FS}(X,Y)) : \sigma(x'_0)=y\}$ for each $y\in B$. Clearly, $x'_0\in A$, $y_0\in B$, and $D_{x'_0}=D_{y_0}$.
			
			Since $d_2(X)-d_1(X)=d_2(Y)-d_1(Y)=1$, we have $d_1(X-\{x'\})+d_2(X-\{x'\})\geq d_1(X)+d_2(X)-1=s-1$ and $d_1(Y-\{y_0\})+d_2(Y-\{y_0\})\geq d_1(Y)+d_2(Y)-1=t-1$. Thus, for each $x'\in A$, we obtain 
			$$g(X-\{x'\},Y-\{y_0\})\geq g(X,Y)-5>6(n-1)-3.$$ Furthermore, $X-\{x'\}$ is connected. Thus, by the induction hypothesis, $\textup{FS}(X,Y)[D_{x'}]\cong\textup{FS}(X-\{x'\},Y-\{y_0\})$ is connected for each $x'\in A$. By a similar argument, $\textup{FS}(X,Y)[D_{y}]\cong\textup{FS}(X-\{x'_0\},Y-\{y\})$ is also connected for each $y\in B$.
			
			Let $H$ be a connected component of $\textup{FS}(X,Y)$  with $D_{x'_0}=D_{y_0}\subseteq V(H)$.
			 Then, we next prove that $\textup{FS}(X,Y)=H$.

			Firstly, we show that $D_{x'}\subseteq V(H)$ for each $x'\in A\setminus\{x'_0\}$.  Since $d_1(X)>\frac{n}{2}$, there exist $z'\in N_X(x')\cap N_X(x'_0)$. Let $y_1,y_2$ be two distinct neighbor vertices of $y_0$, and let $\sigma\in D_{x'}$ with $\sigma(x')=y_0$, $\sigma(z')=y_1$ and $\sigma(x'_0)=y_2$. Then $\Sigma=y_0y_1,y_0y_2$ is a sequence of $(X,Y)$-friendly swaps transforming $\sigma$ into  some bijection $\sigma_1\in D_{x'_0}$, and thus $D_{x'}\subseteq V(H)$ for each $x'\in A$.
			
			 Secondly, we show that $D_{y}\subseteq V(H)$ for each $;y\in B\setminus\{y_0\}$.   For each $y\in B\setminus\{y_0\}$ and $x'\in A\setminus \{x'_0\}$, there exists $\sigma\in D_y$ satisfying $\sigma(x')=y_0$, which implies that $D_y\cap D_{x'}\neq \emptyset$. Thus, $D_{y}\subseteq V(H)$ for each $y\in B$.
			 
			 Finally, we show that $\sigma \in V(H)$ for each $\sigma \in V(\textup{FS}(X,Y))\setminus( \cup_{x'\in A}D_{x'}\cup_{y\in B}D_{y})$. Clearly, we have $\sigma^{-1}(y_0)\in N_X(x'_0)$ and $\sigma (x'_0)\in N_Y(y_0)$. Hence, $(\sigma (x'_0),y_0)\circ \sigma$ and $ \sigma$ are adjacent in $\textup{FS}(X,Y)$,  and $(\sigma (x'_0),y_0)\circ \sigma\in D_{x'_0}$, which implies that $\sigma \in V(H)$ for each $\sigma \in V(\textup{FS}(X,Y))\setminus( \cup_{x'\in A}D_{x'}\cup_{y\in B}D_{y})$.
			 
			 Therefore, $\textup{FS}(X,Y)=H$ is connected.
			 
			 \textbf{Subcase 3.5.} $d_2(X)-d_1(X)=1$ and $d_2(Y)-d_1(Y)=0$.
			 
			 Since $s\leq t$, we have $d_1(X)+d_2(X)=2d_1(X)+1\leq d_1(Y)+d_2(Y)=2d_1(Y)$. Thus,  we obtain that $d_1(Y)>d_1(X)>\frac{n}{2}$ and $g(X,Y)=2(2d_1(X)+1)+6d_1(Y)\geq 6n-3$, which implies that $2d_1(X)+3d_1(Y)\geq 3n-2$.  By  Lemma \ref{113}, $\textup{FS}(X,Y)$ is connected.
			 
			 \textbf{Subcase 3.6.} $d_2(Y)-d_1(Y)=1$ and $d_2(X)-d_1(X)=0$.
			 
			 Since $s\leq t$, we have $d_1(X)+d_2(X)=2d_1(X)\leq d_1(Y)+d_2(Y)=2d_1(Y)+1$. Thus,  we obtain that $d_1(Y)\geq d_1(X)>\frac{n}{2}$ and $g(X,Y)=4d_1(X)+3(2d_1(Y)+1)\geq 6n-3$, which implies that $2d_1(X)+3d_1(Y)\geq 3n-3$. By Lemma \ref{wl7}, $\textup{FS}(X,Y)$ is connected.
			 
			 
			 Combining the above arguments, we complete the proof of Case 3.
			 
			 Combining Case 1, Case 2 and Case 3, $\textup{FS}(X,Y)$ is connected.
			 
			 By induction, the proof is complete.
		\end{proof}
		
			\begin{remark}\label{r1}
			Let $n\geq4$ be an even number, and let $K_n\setminus M$ denote the graph obtained from $K_n$ by deleting a perfect matching $M$, i.e., $n/2$ mutually disjoint edges.	Then $2\min(\delta(C_n),\delta(K_n\setminus M))+3\max(\delta(C_n),\delta(K_n\setminus M))=3n-2$, $g(C_n,K_n\setminus M)=6n-4$, and $\textup{FS}(C_n,K_n\setminus M)$ is disconnected by Lemma \ref{lem33}. Thus, both the lower bound $3n-1$ in Theorem \ref{t1} and the lower bound $6n-3$ in Theorem \ref{t2} are optimal. This example was first mentioned by  Mawhinney \cite{Ma}.
		\end{remark}
		
		\section{Conclusion}
		
		In this paper, we  consider the influence of $d_2(X)$ and $d_2(Y)$ on the connectivity of $\textup{FS}(X,Y)$, and  prove Theorem \ref{t2}. To this end, we first establish Theorem \ref{t3} and Theorem \ref{t1}. Clearly, Theorem \ref{t1} is completely subsumed by Theorem \ref{t2}. 	The following Proposition \ref{p3} shows that Theorem \ref{t3} is not subsumed by Theorem \ref{t2}.



		\begin{proposition}\label{p3}
			There exists graphs $X$ and $Y$ on $n$ vertices such that $\Delta_2(X)+\delta_2(Y)\geq2n+1$ and $g(X,Y)<6n-3$.
		\end{proposition}
		\begin{proof}
			Let $V_1, V_2, V_3, V_4,V_5$  be a partition of $V(X)$ such that $|V_1|=|V_2|=|V_4|=|V_5|=2t$ and $|V_3|=2r$, where $n=8t+2r$, $t\geq5$ and $1\leq r\leq t$. If $u$ and $v$ are two distinct vertices such that $u\in V_i$, $v\in V_j$ and $i\neq j$, then $uv\in E(X)$ if and only if $|j-i|=1$. For each $i\in \{1,2,3,4,5\}$, the adjacencies between the vertices in $V_i$ are arbitrary. By direct inspection, we have $d_1(X)+d_2(X)\leq 2(4t-1)=8t-2$ and $\Delta_2(X)= |N_X[v_2]\cup N_X[v_3]|=6t+2r$, where $v_2\in V_2$ and $v_3\in V_3$.
			
			Let $U_1,U_2,U_3$  be a partition of $V(Y)$ such that $|U_1|=|U_3|=3t+r-2$ and $|U_2|=2t+4$, and let $u_1\in U_1$ and $u_2\in U_2$. If $x$ and $y$ are two distinct vertices such that $x\in U_i$, $y\in U_j$ and $i\neq j$, then $xy\in E(Y)$ if and only if $|j-i|=1$ and $\{x,y\}\neq\{u_1,u_2\}$. Furthermore, $U_1$ and $U_3$ are two cliques, and $U_2$ is an independent set. Then $d_Y(u_1)=5t+r$, $d_Y(x)=5t+r+1$ for each $x\in (U_1\setminus\{u_1\})\cup U_3$, $d_Y(u_2)=6t+2r-5$, and $d_Y(y)=6t+2r-4$ for each $y\in U_2\setminus\{u_2\}$. Hence, we have $d_1(Y)+d_2(Y)= \delta_2(Y)=(5t+r)+(5t+r+1)=10t+2r+1$.
			
			Therefore, we conclude that $\Delta_2(X)+\delta_2(Y)=(6t+2r)+(10t+2r+1)=2n+1$ and $g(X,Y)\leq 2(8t-2)+3(10t+2r+1)=46t+6r-1<6n-3$.
		\end{proof}
		
		Furthermore, by applying Theorem \ref{t3}, we obtain the following Theorem \ref{t4}, which provides a negative answer to Conjecture \ref{c5}. To this end, we first introduce a result of  Norin \cite{NS} et al.
		
			\begin{lemma}[\upshape\cite{NS}]\label{bl2}
			Let $G$ be a graph on $n\geq2$ vertices with $\delta(G)\geq \frac{51n}{100}-1$. Then $\Delta_2(G)>\frac{173n}{250}$.
		\end{lemma}
		
			\begin{theorem}\label{t4}
			Let $X$ and $Y$ be  two connected graphs on $n\geq2$ vertices. If $\delta(X)\geq \frac{51n}{100}-1$ and $\delta(Y)\geq \frac{327n}{500}$, then $\textup{FS}(X,Y)$ is connected.
		\end{theorem}
		\begin{proof}
			Since $\delta(X)\geq \frac{51n}{100}-1$ and $\delta(Y)\geq \frac{327n}{500}$, both $X$ and $Y$ are connected. By Lemma \ref{bl2}, we have $\Delta_2(X)>\frac{173n}{250}$, and thus \begin{align*}
				\Delta_2(X)+\delta_2(Y)&\geq\Delta_2(X)+2\delta(Y)\\
				&>\frac{173n}{250}+\frac{327n}{250}\\&=2n,
			\end{align*}
			which implies  $\Delta_2(X)+\delta_2(Y)\geq 2n+1$. By Theorem \ref{t3}, $\textup{FS}(X,Y)$ is connected.
		\end{proof}
		
		By Theorem \ref{t4}, we have the following result.
		
		\begin{corollary}\label{c6}
			For any fixed constant $c>0$, there exist three positive integers $n,t_1,t_2$ satisfying $$2 \min\{t_1, t_2\} + 3 \max\{t_1, t_2\} \leq 3n - c, \quad t_1 \leq n - 1, \quad t_2 \leq n - 1.$$If  two connected  $n$-vertex graphs $X$ and $Y$ with $\delta(X) = t_1$ and $\delta(Y) = t_2$, then $\textup{FS}(X,Y)$ is connected.
		\end{corollary}
		\begin{proof}
			Let $t\geq \max\{1,\frac{c}{9}\}$ be an integer, and let $n=500t$, $t_1=255t-1$, and  $t_2=327t$. Then $2 \min\{t_1, t_2\} + 3 \max\{t_1, t_2\}=2t_1+3t_2=3n-(9t+2)\leq 3n-c$. On the other hand, since $\delta(X)=t_1=\frac{51n}{100}-1$, $\delta(Y)=t_2=\frac{327n}{500}$ and Theorem \ref{t4}, $\textup{FS}(X,Y)$ is connected. 
		\end{proof}

		Clearly, graphs $X$ and $Y$ satisfying the requirements in the proof of Corollary \ref{c6} exist. A concrete example is $X\cong K_{255t-1}\vee \overline{K_{245t+1}}$ and $Y \cong K_{327t}\vee \overline{K_{173t}}$.

		\section*{\bf Funding}
		
		This work is  supported by the National Natural Science Foundation of China (Grant Nos. 12371347, 12271337).
		
		\section*{AI Declaration}
		
	Our initial idea was to investigate the connectivity of $\textup{FS}(X,Y)$ by introducing the second smallest degree, rather than relying solely on the minimum degree. The main arguments and their proofs gradually took shape through discussions with GPT-6 Pro (OpenAI). We used  GPT-6 Pro (OpenAI) for preliminary exploratory research and to generate the initial draft of the manuscript. Subsequently, based on our own understanding, we refined the proofs and provided further details, and adjusted the overall structure of the paper to enhance readability, ultimately leading to the current version. The authors have verified all proofs and computations in this paper and take full responsibility for all mathematical proofs and the final text.

	\end{spacing}
\end{document}